\documentclass[reqno,12pt]{amsart}

\usepackage[T1]{fontenc}
\usepackage{lmodern}

\makeatletter
\usepackage{fullpage}
\usepackage{mathtools}
\usepackage{textcmds}  
\usepackage{amsmath, amssymb, amsfonts, amstext, verbatim, amsthm, mathrsfs, stmaryrd}
\usepackage[mathcal]{eucal}
\usepackage{graphicx}
\usepackage{caption,subcaption,float}
\usepackage[all,cmtip,2cell]{xy}
\usepackage{pgf,tikz,pgfplots}
\pgfplotsset{compat=1.15}
\usetikzlibrary{arrows}
\usetikzlibrary{positioning}
\usetikzlibrary{quotes}
\usepackage{tikz-cd}
\usetikzlibrary{calc}
\usepackage[scr=boondox,  
            cal=esstix]   
           {mathalpha}
\usepackage{enumerate}
\usepackage{enumitem}
\usepackage[colorlinks=true,linkcolor=blue,citecolor=blue,urlcolor=blue,citebordercolor={0 0 1},urlbordercolor={0 0 1},linkbordercolor={0 0 1}]{hyperref} 
\usepackage[alphabetic]{amsrefs} 
\usepackage[nameinlink]{cleveref}

\usepackage{enotez}
\setenotez{backref=true}

\def\makeCal#1{%
\expandafter\newcommand\csname c#1\endcsname{\mathcal{#1}}}
\def\makeBB#1{%
\expandafter\newcommand\csname b#1\endcsname{\mathbb{#1}}}
\def\makeFrak#1{%
\expandafter\newcommand\csname f#1\endcsname{\mathfrak{#1}}}
\def\makeRM#1{%
\expandafter\newcommand\csname r#1\endcsname{\mathrm{#1}}}

\count@=0
\loop
\advance\count@ 1
\edef\y{\@Alph\count@}%
\expandafter\makeCal\y
\expandafter\makeBB\y
\expandafter\makeFrak\y
\expandafter\makeRM\y
\ifnum\count@<26
\repeat

\theoremstyle{plain}
\newtheorem{thm}{Theorem}[section]
\newtheorem{cor}[thm]{Corollary}
\newtheorem{lem}[thm]{Lemma}

\newtheorem{claim}[thm]{Claim}

\newtheorem{prop}[thm]{Proposition}
\newtheorem{quest}[thm]{Question}

\theoremstyle{definition}
\newtheorem{rem}[thm]{Remark}

\newtheorem*{thm*}{Theorem}
\newtheorem*{prop*}{Proposition}

\DeclareMathOperator{\SL}{SL}

\DeclareMathOperator{\Gr}{Gr}

\def\cal{\mathcal}

\usepackage{pbox}
\usepackage[normalem]{ulem}

\makeatletter

\begin{document}

\title[Tautological ring of strata]{Tautological ring of the strata of differentials in genus one}
\author[P. Devkota]{Prabhat Devkota}
\address{Institut f\"ur Mathematik\\
Goethe-Universit\"at Frankfurt\\
Robert-Mayer-Stra{\ss}e 6-8\\
Frankfurt am Main, 60325 Germany}
\email{devkota@math.uni-frankfurt.de}
\maketitle

\begin{abstract}
  In this paper, we prove that the tautological ring of the (compactified) stratum of abelian differentials in genus one surjects (via the cycle class morphism) onto the subring of the cohomology ring consisting of the Hodge classes (i.e. the cohomology classes of the Hodge type $(p,p)$). The subring of Hodge classes is thus spanned by the classes of the components of the boundary strata. Regarding the relations between the boundary strata in the cohomology, we show for certain signatures that they are generated by the pushforwards of the relations between codimension one or codimension two cycles in some closed boundary stratum.
\end{abstract}
\section{Introduction}\label{sec:intro}
For $g\ge 0$ and an $n$-tuple $\mu=(m_1,\ldots,m_n)$ of integers with $\sum_im_i=2g-2$, denote by $\cH_{g,n}(\mu)$ the {\em moduli space (or stratum) of abelian differentials}, parameterizing $n$-pointed curves $(C;p_1,\ldots,p_n)\in \cM_{g,n}$, along with a meromorphic differential $\omega$ on $C$ such that $\text{div}(\omega)=\sum_im_ip_i$. Here, we consider the differential $\omega$ only up to rescaling by a complex number in $\bC^*$ (i.e., $\cH_{g,n}(\mu)$ is the {\em projectivized stratum}), and thus is naturally a subvariety of $\cM_{g,n}$.

In \cite{bcggm}, a smooth (as a Deligne-Mumord stack) and projective compactification with a normal crossing boundary was constructed (the projectivity was proven subsequently in \cite{cghms,ccm}). We denote by $\overline\cH_{g,n}(\mu)$ this compactification given by the {\em moduli space of multi-scale differentials}. If the signature $\mu$ and $g,n$ are clear from the context, we will frequently denote $\cH\coloneqq \cH_{g,n}(\mu)\eqqcolon \cH(\mu)$ and $\overline\cH\coloneqq \overline\cH_{g,n}(\mu)\eqqcolon \overline\cH(\mu)$.

With the moduli spaces and their compactifications at hand, an important question in their study is to understand their Chow and cohomology rings. For the strata of differentials, paralleling the definition for $\overline\cM_{g,n}$, one can define (see \cite{cmz}) a subring of naturally and geometrically defined classes, called the tautological ring. Denote by $R^*(\overline\cH)\subset \text{CH}^*(\overline\cH)$ the (biggest version of the) tautological ring of $\overline\cH$ and by $RH^*(\overline\cH)$ its image in the cohomology (we will recall the precise definition below). One can then ask whether this tautological ring exhausts all of the Chow or cohomology rings. In genus 0, the answer is affirmative, as shown in \cite{Devkotacohomology}, building on the analogous result for $\overline{M}_{0,n}$ due to Keel \cite{keel}. Additionally, for the strata of holomorphic type (that is, $m_i>0$ for all $i$), the hyperelliptic strata and the strata for various signatures in genus 3 also have their Chow (or cohomology) rings equal to their tautological rings (see \cite{devkota_lee_genus3}). On the other hand, \cite{devkota_grushevsky} showed that for larger genera, the tautological ring is quite smaller than the Chow or cohomology ring.

In this paper, we look to tackle this question in genus one. Suppose $\mu=(m_1,\ldots,m_n)$ with $\text{gcd}(m_1,\ldots,m_n)=d$ and $\sum_im_i=0$. If $d\ge 2$ then the moduli space $\cH(\mu)$ is usually disconnected -- see \cite{chencoskun} or \cite{boissymero}. So, to simplify the notation, by $\cH(\mu)$ will always refer to the {\em primitive} component, that is, the component consisting of differentials $\omega$ on a genus one curve that is not obtained by taking a $k^{\text{th}}$ power of a differential $\eta\in \cH(\mu/k)$ for an integer $k>1$ that divides $d$. Such component is said to have {\em rotation number} one in \cite{boissymero}.

In \cite{petersen_genus_one}, Petersen proved that the cycle class morphism $R^*(\overline\cM_{1,n})\rightarrow H^{2*}(\overline\cM_{1,n})\coloneqq \bigoplus_kH^{2k}(\overline\cM_{1,n})$ is surjective. In particular, the even degree cohomology is of Hodge-Tate type.

For $\overline\cH$, however, the surjectivity of the tautological ring onto the even cohomology ring is a bit too strong to ask for. Instead, it is more prudent to ask the following question:
\begin{quest}\label{question:tautological_ring_genus_one}
  Is the cycle class morphism $R^*(\overline\cH)\rightarrow \bigoplus_k H^{k,k}(\overline\cH)$ surjective?
\end{quest}
Indeed, in \cite{petersen_genus_one}, Petersen uses Hodge-theoretic Eichler-Shimura isomorphism to study the cohomology of local systems on $\cM_{1,1}$ -- that these cohomology groups are related to the spaces of modular forms for the full modular group $SL_2(\bZ)$. The counterpart for $\overline\cH(\mu)$ will be the study of the cohomology of the analogous local systems on the modular curve $Y_1(d)$, where $d=\text{gcd}(m_1,\ldots,m_n)$, that is, to study the spaces of modular forms for the congruence subgroups $\Gamma_1(d)\subset SL_2(\bZ)$. However, unlike for $\cM_{1,1}$ (that is, the $d=1$ case), cusp forms of odd weights can exist on $Y_1(d)$, which indicates why surjectivity onto entire even cohomology ring is too strong to ask for in \Cref{question:tautological_ring_genus_one}. Indeed, already in degree 2, there can be non-trivial classes in $H^{2,0}(\overline\cH)$ (cf. \Cref{rem:non-tautological_even_cohomology}).

Nonetheless, with the restriction of the codomain to the Hodge classes, we answer the question affirmatively:
\begin{thm}\label{thm:main_thm}
  For any $\mu=(m_1,\ldots,m_n)$ with $\sum_im_i=0$, the tautological ring $R^*(\overline\cH(\mu))$ surjects onto $\bigoplus_k H^{k,k}(\overline\cH(\mu))$ via the cycle-class morphism.
\end{thm}
Regarding the relations, of course there will be WDVV relations as well as Getzler's relations pulled back from $\overline\cM_{1,n}$. Additionally, as in \cite[Theorem 3]{Devkotacohomology}, there will be extra relations coming from the torus-invariant subvarieties in the fibers of the morphism $\overline\cH(\mu)\rightarrow \overline\cM_{1,n}$. However, these relations do not determine all the relations among the boundary strata, either in tautological (Chow) ring $R^*(\overline\cH(\mu))$ or in cohomology. Indeed, when $1<p<11$ is prime then $\overline\cH(p,-p)$ is an irreducible, smooth rational curve whose boundary has cardinality $|\overline\cH(p,-p)\setminus\cH(p,-p)|\ge 2$. Consequently, all boundary points are equivalent in both Chow and cohomology rings, and these relations cannot be recovered from the aforementioned relations among the boundary strata. In fact, even when $\mu=(m_1,\ldots,m_n)$ with $n\ge 3$, there can be relations between boundary divisors in $\overline\cH(\mu)$ that are not pulled back from some modular curve $\overline\cH(d,-d)$ -- see \cite[Rem. 5.3]{devkota_grushevsky} (also \cite[Example 4.4]{chen_larson}).

The moduli space $\overline\cH(\mu)$ is a filtered topological space
\[\overline\cH(\mu)=D^{[n-1]}\supset D^{[n-2]}\supset\ldots\supset D^{[-1]}=\emptyset,\]where $D^{[p]}$ is the union of all the boundary strata of dimension at most $p$. Associated to this filtration is the spectral sequence
\[E_1^{p,q}=H_c^{p+q}(D^{[p]}\setminus D^{[p-1]})\implies H^{p+q}(\overline\cH(\mu)).\]
In view of this spectral sequence, for any $\mu=(m_1,\ldots,m_n)$ with $\sum_im_i=0$, we have at least two types of relations between the boundary strata in tautological ring:
\begin{enumerate}
\item The pushforward of the relation between codimension one cycles (divisors) in some boundary stratum $D_\Gamma\subset \overline\cH(\mu)$ represented by some level graph $\Gamma$. These will be the linear combinations of the classes of boundary strata killed off in the $E_1$-page of the aforementioned spectral sequence.
\item The pushforward of the relations between codimension two cycles in some boundary stratum $D_\Gamma\subset \overline\cH(\mu)$. These will be the linear combinations of the classes of the boundary strata killed off in the $E_2$-page of the spectral sequence.
\end{enumerate}
In view of \Cref{eq:ses_leray} as well as \cite[Thm. 1.3, Prop. 3.8]{petersen_genus_one}, the second class of relations are really meant to be Getzler-type relations corresponding to the classes in $\Gr_4^WH^3(F(U,k))^{SL_2(\bZ)}$, where $F(U,k)$ is the configuration space of $k$ points on complement $U$ of a point on an elliptic curve.
\begin{quest}\label{question:tautological_relations}
  Do these two collections of relations $\bQ$-linearly generate all the relations between the boundary strata in the tautological (cohomology) ring $RH^*(\overline\cH(\mu))$? In particular, are the diffrentials $d_r$ trivial on $E_r^{p,p}$ for all $r\ge 3$?
\end{quest}
The difficulty in answering this question affirmatively boils down to difficulty in proving triviality of $\Gr_F^k\Gr_{2k}^WH^{2k-1}(\cH_{1,n}(\mu))$ for all $n$-tuples $\mu=(m_1,\ldots,m_n)$ with $\sum_im_i=0$. Nonetheless, in some cases, we prove such a vanishing:
\begin{prop}\label{prop:odd_cohomology_graded_piece}
  If $\mu=(m_1,\ldots,m_n)$ such that $|m_i|=d\coloneqq\text{gcd}(m_1,\ldots,m_n)$ for some $i$ then $\Gr_F^k\Gr_{2k}^WH^{2k-1}(\cH(\mu))$ is trivial for all $k\ge 3$ and $\Gr_4^WH^3(F(U,n-2))^{SL_2(\bZ)}$ surjects onto $\Gr_F^2\Gr_4^WH^3(\cH(\mu))$.
\end{prop}
However, even when $\mu=(m_1,\ldots,m_n)$ with $m_1=1$, the boundary of $\overline\cH(\mu)$ can still contain a component that parameterizes differentials on genus one curves with signature $\mu_0$ that no longer satisfies the hypothesis of the preceding proposition. So we are only able to answer \Cref{question:tautological_relations} in few very special cases:
\begin{prop}\label{prop:relations_special_case}
  If $\mu=(\mu',0^{n-4})$, where $\mu'=(m_1,\ldots,m_4)$ with $|m_i|\le d\coloneqq\text{gcd}(m_1,\ldots,m_4)$ for some $i$ then the answer to \Cref{question:tautological_relations} for $\overline\cH(\mu)$ is affirmative.
\end{prop}
Of course if $|m_i|<d$ then only three entries of $\mu$ are non-zero, but then these three entries are allowed to be strictly larger than $d$.

\begin{rem}
On the other hand, we do not check whether the cycle class morphism when restricted to the tautological ring is injective. Of course, if $p\ge 11$ is prime then $\overline\cH(p,-p)$ is a curve of positive genus (see \cite{mazur_modular_curves} or \cite[Prop. 2.1]{devkota_grushevsky}). Consequently, the boundary points are now no longer rationally equivalent, even though they are still homologically equivalent, so the injectivity would fail if we were to consider the tautological ring with integer coefficients. However, with $\mathbb{Q}$-coefficeints, the cycle-class morphism is still injective by the results of Manin and Drinfeld \cite{drinfeld_modularcurves}.
\end{rem}

In the appendix, we compare the birational types of the strata of differentials in genus one. In particular, we prove:
\begin{prop}[\Cref{cor:birational_strata}]
  If $\mu=(m_1,\ldots,m_n)$ with $\sum_im_i=0$ and $d\coloneqq \text{gcd}(m_1,\ldots,m_n)$ then $\cH(\mu)$ is birational to $\cM_{1,n-1}$ if $d=1$ and to $\cH(d,0^{n-2},-d)$ if $d\ge 2$.
\end{prop}
Of course, in addition to being significant in the proof of our main results, this proposition could also be of independent interest. For example, the numerical invariants, like Kodaira dimension or the first Betti number (in the compactified case), that are known to be birational invariants, only depend on the $\text{gcd}$ of $m_i$'s in genus one.

\subsection*{Acknowledgments}
The author would like to give special thanks to Samuel Grushevsky for helpful discussions as well as for the proof of \Cref{prop:SLnZ}. He would also like to thank Martin M{\"o}ller for fruitful discussions especially around the arguments of \Cref{subsection:no_rational_tails} and \Cref{subsection:general_graphs}. Additionally, thanks to Samir Canning for telling the author about the paper \cite{petersen_genus_one}. Finally, the author would like to extend special thanks to Dan Petersen. The discussion with him when he visited Stony Brook in early May 2026 helped the author elucidate the ideas in his paper \cite{petersen_genus_one} better.\\
The research of the author was supported in part by the Alexander von Humboldt Research Fellowship and also by the DFG-project Collaborative Research Centre TRR 326 “Geometry and Arithmetic of Uniformized Structures.”.
\subsection*{AI Usage} The initial draft of this manuscript was written only with occasional use of AI for some background sanity checks and literature search; all the ideas of the proofs had come either from the author himself or via discussions with the people mentioned in Acknowledgments, without the aid of AI. The only difference in this version is the inclusion of \Cref{subsection:multiscale_fibers} (and appropriate adjustments of the subsequent subsections), to make this paper independent of the results in \cite[\S 3]{ccm}.\footnote{We thank the authors of \cite{ccm} for being gracious and receptive about the possible mistake in \cite[\S3]{ccm}.} This, and only this subsection involves the ideas that originated from the use of AI. Nonetheless, the entirety of the paper was written completely by the author, so he takes full responsibility for the arguments in this paper.

\section{Background}
\label{sec:prelim}
In this section, we recall the notion of moduli space of multi-scale differentials as constructed in \cite{bcggm,bcggm_ivc} and summarize the results (and further notions) from \cite{bcggm,ccm,cmz} that will be important in our discussion below.

\subsection{The multi-scale compactification}
The boundary $\partial \cH\coloneqq \overline\cH\setminus\cH$ is a normal crossing divisor and is stratified by (enhanced) level graphs. An enhanced level graph $\Gamma$ consists of a dual graph of a stable curve $(C;p_1,\ldots,p_n)$ (whose vertices $V(\Gamma)$ correspond to the components of $C$, edges $E(\Gamma)$ to the nodal singularities of $X$ and legs to the marked points $p_i$), together with a level function $\ell:V(\Gamma)\rightarrow \bZ$ and enhancements $\kappa_e$ for each edge $e\in E(\Gamma)$. The images of the level function $\ell$ is normalized to be $\{0,-1,\ldots,-L\}$, with the level 0 called the {\em top level} and level $-L$ the {\em bottom level} of $\Gamma$. Additionally, we will denote by $\Gamma_{>i}$ the subgraph of $\Gamma$ containing the vertices and (half-)edges strictly above level $i$. The edges connecting vertices of same level are called {\em horizontal} and those connecting vertices of different level are called {\em vertical}.

A {\em multi-scale differential} then consists of a meromorphic differential on each component $C_v,\ v\in V(\Gamma)$ of the stable curve, having zeros and poles of prescribed order at the marked point $p_i$ as well as a zero (resp. pole) of order $\kappa_e-1$ (resp. $-\kappa_e-1$) at the node/edge $e$ if the edge goes down (resp. up) from $v$. The simple poles on the two ends of a horizontal edge are required to have opposite residues. The differentials must additionally satisfy the Global Residue Condition (GRC): if a connected component $\mathfrak{c}$ of $\Gamma_{>i}$ contains no marked pole the sum of residues at the poles on the upward pointing edges at level $i$ joining a vertex on $\mathfrak{c}$ is equal to zero. And finally, there is an additional combinatorial data of prong-matching at every vertical node/edge, i.e. an order-reversing isomorphism $\mathbb{Z}/(\kappa_e)\cong \mathbb{Z}/(\kappa_e)$, where the domain and range represent the choices of tangent directions at the two preimages (in the normalization) of the node, such that in the local coordinates, the differentials take the standard normal form.

In summary, a multi-scale differential in $\overline\cH(\mu)$ is a tuple $(C;p_1,\ldots,p_n;\Gamma,\omega,\sigma)$, where $(C;p_1,\ldots,p_n)$ is an $n$-pointed stable curve, $\Gamma$ is an enhanced level graph compatible with the underlying dual graph of the stable curve, $\omega=(\omega_v)_{v\in V(\Gamma)}$ is a collection of meromorphic differentials on each component of $C$ with prescribed orders of zeros and poles (satisfying Global Residue Condition) and $\sigma$ is a choice of prong-matching on each vertical edge of $\Gamma$. For brevity, it is frequently convenient to ignore parts of the data from the notation and simply denote the multiscale differential by $(X,\omega)$ or $(X;p_1,\ldots,p_n;\omega)$ or even just $\omega$.

The moduli space of multi-scale differentials then parameterizes equivalence classes of multi-scale differentials, up to the action of {\em level rotation torus}. This is a torus isogeneous to $(\bC^*)^{L+1}$, that acts by simultaneously rescaling the differentials of the same level and rotating the prong-matchings. For any $\Gamma$, the boundary stratum $D_\Gamma\subset\overline\cH$ will then be the closure of the locus parameterizing the multi-scale differentials compatible the enhanced level graph $\Gamma$. If $\Gamma$ has $L$ levels below the top and $H$ horizontal edges then $\text{codim}_{\overline\cH}(D_\Gamma)=L+H$. Also, for each enhanced level graph $\Gamma$ with $L+1$ levels $0,-1,\ldots,-L$, it will be convenient to speak of {\em level passages} $1,\ldots, L$, where the $i^{\text{th}}$ level passage is the imaginary horizontal line between level $-i+1$ and $-i$. And for convenience, we will denote by $\text{LG}_{L,H}$ the collection of all enhanced level graphs with $L+1$ levels and $H$ horiozntal edges in $\overline\cH$.

We will now recap what we will need about the equivalence classes of prong-matchings. Given an enhanced level graph $\Gamma$ with enhancements $\{\kappa_e\}$ on the vertical edges, there are altogether $\prod_e\kappa_e$ possible choices of prong matchings on a compatible multiscale differential. Then understanding the equivalence classes of prong matchings amounts to understanding the equivalence classes under the rotation of the prongs by the level rotation group $R_\Gamma\cong \mathbb{Z}^{L(\Gamma)}$ whose $i^{\text{th}}$ factor acts on the $i^{\text{th}}$ level passage by diagonally turning in a fixed direction the the prong-matchings at each edge crossing this level passage. The stabilizer of all the prong-matchings simultaneously is called the \textit{twist group}. The subgroup \textit{simple twist group} $Tw_\Gamma^s\subset Tw_\Gamma$ consists of elements that can be written as a product of prong rotations that act on one level passage only. The quotient $Tw_\Gamma/Tw_\Gamma^s$ is called the \textit{group of ghost automorphisms}. As explained in \cite[\S 2.2]{ccm}, the isotropy group of a multi-scale differential $(C,\omega)$ is an extension of the group of automorphisms $\text{Aut}(C,\omega)$ by the group of ghost automorphisms.

\subsection{Boundary strata of $\overline{\cH}(\mu)$}\label{sec:boundary_correspondence}
The boundary $\partial\cH \coloneq \overline\cH\setminus\cH$ of the multi-scale compactification is stratified by the enhanced level graphs. Given an enhanced level graph $\Gamma$, we will denote by $D_\Gamma$ the (closed) boundary stratum given by the closure of the locus of multi-scale differentials compatible with the enhanced level graph $\Gamma$.

For each level $i$ of an enhanced level graph $\Gamma$ with $L+1$ levels, we denote by $\Gamma^{(i)}$ the subgraph of $\Gamma$ consisting of all the vertices and half-edges in the level $i$ of $\Gamma$ (along with the horizontal edges). Then we consider the product $B_\Gamma^{[i]}$ of the unprojectivized generalized strata of differentials at all vertices $v\in V(\Gamma^{(i)})$, subject to all the relevant residue conditions, and up to the action of $\mathbb{C}^*$ that rescales all the differentials on each of the components simultaneously. If $i=0$ or $i=-L$, we will also denote $B_\Gamma^{[i]}$ by $B_\Gamma^\top$ or $B_\Gamma^\bot$, respectively. Put $B_\Gamma\coloneqq\prod_{i=-L}^0 B_\Gamma^{[i]}$ then by \cite[Prop. 4.4]{cmz}, there is a proper stack $D_{\Gamma}^s$ (called a simple boundary stratum) and finite morphisms \[c_\Gamma:D_\Gamma^s\rightarrow D_\Gamma\quad \text{and}\quad p_\Gamma:D_\Gamma^s\rightarrow B_\Gamma,\]
ramified only along the boundary, such that $\frac{\text{deg}(p_\Gamma)}{\text{deg}(c_\Gamma)}=\frac{K_\Gamma}{\ell_\Gamma\cdot|\text{Aut}(\Gamma)|}$. In fact, the discussions of \cite[\S 4]{cmz} shows something more. Suppose $\Delta$ is any degeneration of $\Gamma$ and denote by $D_{\Gamma,\Delta}$ (resp. $B_{\Gamma,\Delta}$) the subset of $D_\Gamma$ (resp. $B_\Gamma$) parameterizing multi-scale differentials compatible with an undegeneration of $\Delta$. Then there analogously is a stack $U_{\Gamma,\Delta}$ and finite morphisms $c_{\Gamma,\Delta}:U_{\Gamma,\Delta}\rightarrow D_{\Gamma,\Delta}$ and $p_{\Gamma,\Delta}:U_{\Gamma,\Delta}\rightarrow B_{\Gamma,\Delta}$. The aforementioned simple boundary stratum $D_\Gamma^s$ is then constructed as the normalization of a cover that dominates all $U_{\Gamma,\Delta}$'s.

In particular, if $\Gamma=\Delta$ then we will frequently denote the open subsets $D_{\Gamma,\Gamma}$ and $B_{\Gamma,\Gamma}$ by $D_\Gamma^o$ and $B_\Gamma^o$, respectively. And the finite morphisms (which are now \'etale covers) $c_{\Gamma,\Gamma}$ and $p_{\Gamma,\Gamma}$ by $c_\Gamma^o$ and $p_\Gamma^o$, respectively. The degrees of these morphisms are explicit: $\text{deg}(p_\Gamma^o)=K_\Gamma/[R_\Gamma:Tw_\Gamma]$ (i.e. the number of prong-matching equivalence classes) and $\text{deg}(c_\Gamma^o)=[Tw_\Gamma:Tw_\Gamma^s]\cdot |\text{Aut}(\Gamma)|$, so that $\text{deg}(p_\Gamma)/\text{deg}(c_\Gamma)=\text{deg}(p_\Gamma^o)/\text{deg}(c_\Gamma^o)$.

\subsection{The tautological ring of the strata}
We finally recall from \cite{cmz} the definition of the (biggest version) of the tautological ring of the strata.
\begin{def}\label{df:taut}
The tautological rings of strata of differentials are the smallest collection of $\bQ$-algebras $R^*(\overline\cH_{g,n}(\mu))\subset CH^*(\overline\cH_{g,n}(\mu))$, for all $g,n,\mu$ which:
\begin{itemize}
    \item contain the~$\psi$ classes for each marked point,
    \item is closed under the pushforward via the map forgetting a marked point of order 0,
    \item is closed under the map $(c_{\Gamma})_*(p_{\Gamma})^*$ for each $\Gamma\in LG_{L,H}$ and each irreducible component of $D_\Gamma$.
\end{itemize}
\end{def}
Note that on the third point, we work with the restriction of $c_\Gamma$ and $p_\Gamma$ to each irreducible component of $D_\Gamma$, instead of union of all the components as a whole. This is what distinguishes the ``biggest'' version of the tautological ring from the smaller versions considered in \cite{cmz}. While the authors of {\em loc. cit.} mostly focus on the smaller versions of the tautological rings, a lot of their discussions follow almost verbatim for the biggest version we consider in this paper -- see \cite{devkota_grushevsky}.

We will denote by $RH^*(\overline\cH)\subset H^{2*}(\overline\cH)$ the image of the tautological ring under the cycle-class homomorphism.

\section{Tautological cohomology of the interior $\cH(\mu)$}
\subsection{Tautological cohomology of $\cH(d,0^{n-1},-d)$}
Throughout this subsection, we will denote by $\cH$ and $\overline\cH$ the (primitive component of the) moduli spaces $\cH(d,0^{n-1},-d)$ and $\overline\cH(d,0^{n-1},-d)$, respectively. Consider the Cartesian diagram:
\[
\begin{tikzcd}
  Y_{1,n}(d) \arrow[r, "\sigma"] \arrow[d, "f"'] \arrow[dr, phantom, "\lrcorner"] 
    & \cM_{1,n} \arrow[d, "g"] \\
  Y_1(d) \arrow[r, "\pi"'] 
    & \cM_{1,1}
\end{tikzcd},
\]
where $Y_1(d)=\cH(d,-d)$ and $Y_{1,n}(d)$ is the corresponding fiber diagram. Here, we view $g$ as the morphism obtained by forgetting all but the first marked point, and $\pi$ as the morphism obtained by forgetting the zero of order $d$. Then we claim that $\cH$ is a Zariski-open subset of $Y_{1,n}(d)$. Indeed, this is clear fiber-wise over $Y_1(d)$: the fiber over $(E;p_0,p_n)$ in $\cH$ consists of $(E;p_0,\ldots,p_n)$ where $p_0,\ldots,p_n$ are all distinct, whereas the corresponding fiber in $Y_{1,n}(d)$ consists of $(E;p_0,\ldots,p_n)$ where $p_0$ is allowed to collide with $p_1,\ldots,p_{n-1}$ (but otherwise, the points are distinct). Consequently, we have the surjection on the pure weight cohomology: $W_mH^m(Y_{1,n}(d))\rightarrow W_mH^m(\cH)$. In particular, for $m=2k$, the $(k,k)$-component $\Gr_F^k\Gr_{2k}^WH^{2k}(\cH)=0$ if $\Gr_F^k\Gr_{2k}^WH^{2k}(Y_{1,n}(d))=0$. We will thus adapt Petersen's argument to conclude the former by proving the latter.

The idea then is to apply the Leray spectral sequence to $f:Y_{1,n}(d)\rightarrow Y_1(d)$:
\begin{equation}\label{eq:leray_ss}
  E_2^{p,q}=H^p(Y_1(d),R^qf_*\mathbb{Q})\implies H^{p+q}(Y_{1,n}(d)).
\end{equation}
Since $g:\cM_{1,n}\rightarrow \cM_{1,1}$ is a topologically locally trivial fiber bundle, the same holds for $f:Y_{1,n}(d)\rightarrow Y_1(d)$ as well. In particular, $R^qf_*\mathbb{Q}$ is a local system obtained by a base change of $R^qg_*\mathbb{Q}$ via the finite morphism $\pi$. Because $Y_1(d)$ is a non-compact curve, as explained in \cite{petersen_genus_one}, the Leray spectral sequence degenerates immediately and reduces to the short exact sequence:
\begin{equation}\label{eq:ses_leray}
  0\rightarrow H^1(Y_1(d),R^{q-1}f_*\bQ)\rightarrow H^q(Y_{1,n}(d))\rightarrow H^q(F(U,n-1))^{\Gamma_1(d)}\rightarrow 0,
  \end{equation}
where $U=E\setminus\{0\}$ and $F(U,k)$ is the configuration space of $k$ distinct ordered points in $U$. In fact, $H^q(F(U,n-1))^{\Gamma_1(d)}=H^q(F(U,n-1))^{SL_2(\bZ)}=H^q(F(U,n-1))^{SL_2(\bQ)}$ (since $\Gamma_1(d)$ and $SL_2(\bZ)$ are both Zariski dense in $SL_2(\bQ)$, e.g. by Borel's density result \cite{borel_density}), so Petersen's result implies that $\Gr_{2k}^WH^1(Y_1(d),R^{2k-1}f_*\bQ)=\Gr_{2k}^WH^{2k}(Y_{1,n}(d))$ for $k\ne0$.

On the other hand, if $\bV_j$ is the variation of Hodge structures over $Y_1(d)$ underlying $\text{Sym}^kH^1(U)$ then Petersen proves that any graded piece of the VHS $R^qf_*\bQ$, for any $q\ge 0$, is a direct sum of the Tate twists of $\bV_{j_\ell}$ for some $j_\ell$'s:
\begin{equation}\label{eq:local_system_direct_sum}
  \Gr_i^WR^qf_*\bQ = \bigoplus_\ell\bV_{j_\ell}(-n_\ell),
\end{equation}
where $j_\ell+2n_\ell =i$ for all $\ell$. By Eichler-Shimura theory, there is a decomposition:
\[H^1(Y_1(d),\bV_j)\otimes \mathbb{C}=H^{j+1,0}\oplus H^{0,j+1}\oplus H^{j+1,j+1},\]where the first two summands correspond to the holomorphic and anti-holomorphic cusp forms of weight $j+2$ on $Y_1(d)$ and the third summand corresponds to Eisenstein series of weight $j+2$. In particular, if $j_\ell+2n_\ell=i$ then:
\[H^1(Y_1(d),\bV_{j_\ell}(-n_\ell))\otimes\bC=H^{j_\ell+n_\ell+1,n_\ell}\oplus H^{n_\ell,j_\ell+n_\ell+1}\oplus H^{j_\ell+n_\ell+1,j_\ell+n_\ell+1}.\] Since the fibers of $f$ are smooth, $\Gr_i^W R^{2k-1}f_*\bQ$ is non-trivial only for $i\ge 2k-1$. So the Eisenstein series summand in the above decomposition has Mixed Hodge Theoretic weight $2j_\ell+2n_\ell+2=j_\ell+i+2\ge j_\ell+2k+1>2k$. Consequently, $\Gr_{2k}^WH^1(Y_1(d),\Gr_i^WR^{2k-1}f_*\bQ)$ only consists of classes coming from the cups forms.

On the other hand, as seen above, the Hodge type of the cohomology classes represented by the cusp forms always are of the form $(p,q)$ for $p\ne q$. So, we have:
\[\Gr_F^k\Gr_{2k}^WH^1(Y_1(d),\Gr_i^WR^{2k-1}f_*\bQ)=0,\]for all $k$ and $i$. Therefore, we can conclude:
\begin{prop}\label{proposition:vanishing_pureweight}
  For each $k$, we have \[\Gr_F^k\Gr_{2k}^WH^{2k}(Y_{1,n}(d))=0=\Gr_F^k\Gr_{2k}^WH^{2k}(\cH)\] unless $k=0$.
\end{prop}
\begin{proof}
  We will show by induction on $i$ that $\Gr_F^k\Gr_{2k}^WH^1(Y_1(d),W_iR^{2k-1}f_*\bQ)=0$ for each $i$. Consider the short exact sequence of local systems:
  \[0\rightarrow W_{i-1}R^{2k-1}f_*\bQ\rightarrow W_i R^{2k-1}f_*\bQ\rightarrow \Gr_i^W R^{2k-1}f_*\bQ\rightarrow 0.\]Then the long exact sequence in cohomology gives:
\[\ldots\rightarrow H^1(Y_1(d),W_{i-1}R^{2k-1}f_*\bQ)\rightarrow H^1(Y_1(d),W_i R^{2k-1}f_*\bQ)\rightarrow H^1(Y_1(d),\Gr_i^W R^{2k-1}f_*\bQ)\rightarrow 0.\]
Applying the exact functors $\Gr_F^k$ and $\Gr_{2k}^W$, and using the induction hypothesis
\[\Gr_F^k\Gr_{2k}^WH^1(Y_1(d),W_{i-1}R^{2k-1}f_*\bQ)=0,\]
we see that:
\[\Gr_F^k\Gr_{2k}^WH^1(Y_1(d),W_iR^{2k-1}f_*\bQ)=\Gr_F^k\Gr_{2k}^WH^1(Y_1(d),\Gr_i^WR^{2k-1}f_*\bQ)=0\]
Since the weight filtration on the local system $R^{2k-1}f_*\bQ$ is bounded from below and stabilizes to $R^{2k-1}f_*\bQ$ itself, this proves $\Gr_F^k\Gr_{2k}^WH^1(Y_1(d),R^{2k-1}f_*\bQ)=0$, and thus the proposition follows.
\end{proof}
\begin{rem}
  Dan Petersen clarified to the author that one can also prove the preceding proposition (especially the part for $Y_{1,n}(d)$), also using the spectral sequence associated to a filtered object. Indeed, if $\cF$ is a variation of MHS on a space $X$ then there is a spectral sequence
  \[E_1^{p,q}=H^{p+q}(X;\Gr_p^W\cF)\implies H^{p+q}(X;\cF).\]
  Since it is a spectral sequence of mixed Hodge structures, applying it to $X=Y_1(d)$ and $\cF=R^{2k-1}f_*\bQ$ gives an alternative argument.
\end{rem}
\begin{rem}\label{rem:non-tautological_even_cohomology}
  Based on Eichler-Shimura, we can give explicit examples of $\overline\cH(\mu)$ whose second cohomology is not tautological. Indeed, take $\mu=(d,0,-d)$, then by the discussion above, $\cH(\mu)$ is two dimensional and is an open subset of $Y_{1,2}(d)$. And $H^1(Y_1(d),R^1f_*\bQ)$ injects inside $H^2(Y_{1,2}(d))$. Since $R^1f_*\bQ\cong \bV_1$, the space of cusp forms $S_3(\Gamma_1(d))$ of weight 3 injects inside $H^2(Y_{1,2}(d))\otimes \bC$. When $d\ge 7$ the space of cusp forms is non-trivial -- see, e.g., \cite[\S 3.9]{modular} (one can also search on the database \cite{lmfdb}). Since $Y_{1,2}(d)\setminus \cH(d,0,-d)$ is a divisor (so has a class of $(1,1)$-Hodge type), whereas these cusp forms of weight 3 will give a class of Hodge type $(2,0)$, we see that $\Gr_2^WH^2(\cH(d,0,-d)$ is non-trivial for $d\ge 7$, and thus $H^2(\overline\cH(d,0,-d))$ has non-trivial classes in $H^{2,0}(\overline\cH(d,0,-d))$. In fact, as long as $d=\text{gcd}(m_1,\ldots,m_n)\ge7$ and $n\ge 3$, the second cohomology will have non-trivial classes in $H^{2,0}(\overline\cH(\mu))$ (indeed, first pullback the non-trivial classes to $\overline\cH(d,0^{n-2},-d)$ from $\overline\cH(d,0,-d)$, then use the argument \'a l\'a \Cref{prop:vanishing_pureweight_general_mu} to see such classes will survive in $\overline\cH(\mu)$).
\end{rem}
Using similar argument, we can also prove the following:
\begin{prop}\label{prop:odd_cohomology_simplest_mu}
  For each $k\ge 3$, we have $\Gr_F^k\Gr_{2k}^WH^{2k-1}(\cH)=0$.
\end{prop}
For $k=2$, these will exactly correspond to the Getzler-type relations on the tautological cohomology ring $RH^*(\overline\cH)$.
\begin{proof}
  The same argument via the use of Eichler-Shimura shows that $\Gr_{2k}^WH^1(Y_1(d),\Gr_i^WR^{2k-2}f_*\bQ)$ again consists of cusp forms, that are always of Hodge type $(p,q)$ for $p\ne q$, as long as $k\ge 2$. Indeed, by \Cref{eq:local_system_direct_sum} we have the direct sum
  \[\Gr_i^WR^{2k-2}f_*\bQ=\bigoplus_\ell\bV_{j_\ell}(-n_\ell)\]
  for $j_\ell+2n_\ell=i$, and thus the Eisenstein series, as elements of $H^1(Y_1(d),\bV_{j_\ell}(-n_\ell))\otimes \bC$ have Mixed Hodge Theoretic weight $2j_\ell+2n_\ell+2\ge j_\ell+2k\ge 2k$, with equality exactly when $j_\ell=0,\ n=k-1$ and $i=2k-2$. That is, $\bV_0(-k+1)\cong\bQ(-k+1)$ is a direct summand of $\Gr_{2k-2}^WR^{2k-2}f_*\bQ$. Of course $\bV_0(-k+1)$ is trivially $SL_2(\bZ)$-invariant, so this is impossible by \cite[Prop. 3.7]{petersen_genus_one} (and the characterization of $\Gr_{i+m}^WH^i(F(U,n))$ in \cite[Prop. 3.3]{petersen_genus_one}).
  
  So, this immediately implies $\Gr_F^k\Gr_{2k}^WH^1(Y_1(d),\Gr_i^WR^{2k-2}f_*\bQ)=0$ for all $k\ge 2$. On the other hand, in the short exact sequence \ref{eq:ses_leray}, since $H^q(F(U,n-1))^{\Gamma_1(d)}=H^q(F(U,n-1))^{SL_2(\bZ)}$, by Petersen's analysis \cite[\S 3]{petersen_genus_one}, $\Gr_{2k}^WH^{2k-1}(F(U,n-1))^{\Gamma_1(d)}=0$ for $k\ge 3$. This proves that $\Gr_F^k\Gr_{2k}^WH^{2k-1}(Y_{1,n}(d))=0$ for $k\ge 3$.

  Now, the result for $\cH$ follows from the Gysin exact sequence. The divisor $D\coloneqq Y_{1,n}(d)\setminus\cH$ is a disjoint union of smooth components, each of which is again isomorphic $\cH(d,0^{n-2},-d)$. So the Gysin exact sequence yields:
  \[H^{2k-1}(\cH)\cong \text{im}(H^{2k-1}(Y_{1,n}(d))\rightarrow H^{2k-1}(\cH))\oplus \text{ker}(H^{2k-2}(D,\bQ(-1))\rightarrow H^{2k}(X)),\]
  so that for $k\ge 3$:
  \[\Gr_F^k\Gr_{2k}^WH^{2k-1}(\cH)\subset \Gr_F^k\Gr_{2k}^WH^{2k-2}(D,\bQ(-1))=\Gr_F^{k-1}\Gr_{2k-2}^WH^{2k-2}(D).\]
  But by \Cref{proposition:vanishing_pureweight}, this vanishes for $k\ge 2$, which completes the proof.
\end{proof}
\begin{rem}\label{rem:main_thm_simple_signature}
  Note that the strata of differentials of genus 1 that manifest in the boundary of $\overline\cH(d,0^{n-1},-d)$ are quite simple: they are again $\overline\cH(d,0^k,-d)$, but with $k<n-1$. In particular, we can complete the proof of \Cref{thm:main_thm} for $\mu=(d,0^{n-1},-d)$ independent of the following subsections of this section. While the discussion of the tautological cohomology of the boundary strata is relegated to \Cref{sec:tautological_cohomology_boundary}, the next section, it will be useful for us to assume \Cref{thm:main_thm} for $\mu=(d,0^m,-d)$ (all $m\ge 0$) for the rest of this section, so we will do so.
\end{rem}
\subsection{Vanishing of $\text{Gr}_F^k\text{Gr}_{2k}^WH^{2k}(\cH)$ for general $\mu$}\label{sec:tautological_cohomology_interior_general}
First, let us assume $d=\text{gcd}(m_1,\ldots,m_n)$ also is equal to one of the $m_i$'s.
\begin{prop}\label{prop:special_signature_m1_is_d}
  Suppose $\mu=(m_1,\ldots,m_n)$ with $\sum_im_i=0$ and $|m_i|=d\coloneqq \text{gcd}(m_1,\ldots,m_n)$ for some $i$. Then $\Gr_F^k\Gr_{2k}^WH^{2k}(\cH(\mu))=0$ for $k\ne 0$.
\end{prop}
\begin{proof}
  Without loss of generality, we can assume $m_1=d$. Put $\mu'=\mu/d = (1,m_2/d,\ldots,m_n/d)$ and denote by $e_i$ the standard unit vector in $\bZ^n$. Then we consider an $n\times n$ upper triangular matrix $A\in SL_n(\bZ)$ whose first row is $\mu'+e_n$ and $i^{\text{th}}$ row is $e_i$ for $i\ge 2$. Then $A$ defines an inclusion of $\cH(\mu')$ into $\delta_{0,\{1,2\}}^o\cong \cM_{1,n-1}$ (really, this is the morphism $\cH(\mu')\rightarrow \cM_{1,n-1}$ obtained by forgetting the first marked point). On $\cH(\mu)$ however, $A$ defines a birational map $\cH(\mu)\dashrightarrow \cH(d,0^{n-2},-d)$: if $\textbf{p}\coloneqq (p_1,\ldots,p_n)^T$ is an $n$-tuple of points on an elliptic curve $E$ with $\sum_im_ip_i\sim 0$ then $(E,\textbf{q})\in \cH(d,0^{n-2},-d)$, where $\textbf{q}=(q_1,\ldots,q_n)^T\coloneqq A\textbf{p}$. This map is not well defined exactly when $q_1$ collides with $q_j$ for $j\ne 1$. Note that $q_j=p_j$ for $j\ge 2$, so $q_1$ cannot collide with $q_n$, and it can collide with at most one $q_j$ for $j\ge 2$ at a time. That is, this rational map naturally extends to an open immersion $\cH(\mu)\hookrightarrow Y_{1,n-1}(d)$, where $Y_{1,n-1}(d)$ is the fiber product we introduced in the previous section. Thus \Cref{proposition:vanishing_pureweight} completes the proof.
\end{proof}
To deal with more general $\mu$, we need to introduce some notations. Put $\cX_1$ to be the moduli stack of genus 1 curve $\cM_{1,1}$ and let $\cX_2\rightarrow \cM_{1,1}$ be the universal elliptic curve. Then we denote by $\cX_n$ the $(n-1)$-fold fiber product $\cX_2\times _{\cX_1}\ldots\times_{\cX_1}\cX_2$. In particular, $\cX_2\cong\cM_{1,2}^{ct}$ and $\cM_{1,n}^{ct}$ is obtained via a proper birational modification of $\cX_n$, with the exceptional divisors centered along the diagonals of $\cX_n$ (note that for $n=2$, we don't need a birational modification since the locus where both points collide is a divisor, and no further/deeper collision is possible). Note that, while we will not pursue that direction, one can also define analogously the tautological rings of $\cX_n$, which, in turn, are closely related to those of $\cM_{1,n}^{rt}$ (see \cite{petersen_wonderful_tautological,tavakol_tautological_rationaltails}).
\begin{prop}\label{prop:vanishing_pureweight_general_mu}
  Given any $\mu=(m_1,\ldots,m_n)$ with $\sum_im_i=0$, we have:
  \[\Gr_F^k\Gr_{2k}^WH^{2k}(\cH(\mu))=0\ \text{for}\ k\ne 0.\]
\end{prop}
\begin{proof}
  Suppose $d\coloneqq \text{gcd}(m_1,\ldots,m_n)$ and put $\mu'=\mu/d$. Then we consider an $n\times n$ matrix $M\in SL_2(\mathbb{Z})$ furnished by \Cref{prop:SLnZ} (or rather the slight modification considered in the proof of \Cref{cor:birational_strata}). In particular, the last row of $M$ is $e_1$, the first row is $\mu'+e_1$ and the sum of entries of each row is 1. Then as discussed in the proof of \Cref{cor:birational_strata}, $M$ defines a birational map $\cH(\mu)\rightarrow \cH(d,0^{n-2},d)$. In fact, since this birational map is not well defined exactly when two or more points collide: i.e., if $M\textbf{p}=(q_1,\ldots,q_n)\eqqcolon \textbf{q}$ with $q_i=q_j$ for some $i,j$ then $M$ is not well defined. As such, $M$ naturally defines a birational automorphism $M:\cX_n\rightarrow \cX_n$ that restricts to an isomorphism between the closures $\widetilde\cH(\mu)$ and $\widetilde\cH(d,0^{n-2},-d)$, respectively, of $\cH(\mu)$ and $\cH(d,0^{n-2},d)$ in $\cX_n$.

  In particular, suppose $L_n$ is the set of partitions of $[n]\coloneqq \{1,\ldots,n\}$ having fewer than $n$ blocks and for $\sigma\in L_n$, denote by $\Delta_\sigma\subset \cX_n$ be the polydiagonal consisting of points $(q_1,\ldots,q_n)$ such that $q_i=q_j$ if $i\sim_\sigma j$. Then
  \[\cH_0(\mu)\coloneqq \cH(\mu)\setminus \left(\bigcup_{\sigma\in L_n}M^{-1}(\widetilde\cH(d,0^{n-2},-d)\cap\Delta_\sigma)\right)\]
  satisfies $\Gr_F^k\Gr_{2k}^WH^{2k}(\cH_0(\mu))=0$ for $k\ne 0$. On the other hand, $\widetilde{\cH}(d,0^{n-2},-d)\cap \Delta_\sigma$ is again isomorphic to $\widetilde\cH(d,0^\ell,-d)$ for $\ell< n-2$. We have already seen that all Hodge classes contained in $\overline\cH(d,0^\ell,-d)$ are tautological (\Cref{rem:main_thm_simple_signature}). So, to conclude that $\Gr_F^k\Gr_{2k}^WH^{2k}(\cH(\mu))=0$ for $k\ne 0$, it is enough to show that the fundamental classes of $\cH(\mu)\cap M^{-1}(\widetilde\cH(d,0^{n-2},-d)\cap\Delta_\sigma)$ are trivial in cohomology of $\cH(\mu)$ for each $\sigma$. But this is also clear: $\Delta_\sigma$ is a pushforward of a boundary stratum in $\overline\cM^{ct}_{1,n}$. Since $M$ is an automorphism of $\cX_n$, it follows that $\cH(\mu)\cap M^{-1}(\widetilde\cH(d,0^{n-2},-d)\cap\Delta_\sigma)$ is cohomologous to the restriction of a tautological class from $\overline\cM_{1,n}$ to $\cH(\mu)$. Thus by \cite{chentautological}, the cohomology class is trivial, in the cohomology of $\cH(\mu)$. Consequently, we have proven $\Gr_F^k\Gr_{2k}^WH^{2k}(\cH(\mu))=0\ \text{for}\ k\ne 0$ for arbitrary $\mu$.
\end{proof}
With this, now we can prove \Cref{prop:odd_cohomology_graded_piece}.
\begin{cor}\label{cor:odd_cohomology_mi_isgcd}
  Suppose $\mu=(m_1,\ldots,m_n)$ with $\sum_im_i=0$ and $|m_i|=d\coloneqq \text{gcd}(m_1,\ldots,m_n)$ for some $i$. Then $\Gr_F^k\Gr_{2k}^WH^{2k-1}(\cH(\mu))=0$ for $k\ge 3$.
\end{cor}
\begin{proof}
  We use the notations from \Cref{prop:special_signature_m1_is_d}: let $A\in SL_n(\bZ)$ be the matrix that induces the inclusion $\cH(\mu)\hookrightarrow Y_{1,n-1}(d)$. Then the complement $D\coloneqq Y_{1,n-1}(d)\setminus \cH(\mu)$ is a divisor whose components are pairwise disjoint. Indeed, put $\textbf{p}=(p_1,\ldots,p_n)$ and $A\textbf{p}=\textbf{q}\coloneqq (q_1,\ldots,q_n)$ then $\textbf{q}\in D$ only if two entries of $\textbf{p}=A^{-1}\textbf{q}$ coincide. But $p_i=q_i$ for $i\ge 2$, so the only coincidence possible is $p_1=p_i$ for some $i$, with deeper collisions not possible.

  In particular, the components of $D$ are all isomorphic to the open subsets of $\delta_{0;\{1,k\}}^o\subset \overline\cH(\mu)$, which, in turn, is the stratum $\cH(m_2,\ldots,m_k+d,\ldots,m_n)$. Then following as in \Cref{prop:odd_cohomology_simplest_mu}, the Gysin exact sequence implies:
  \[H^{2k-1}(\cH)\cong \text{im}(H^{2k-1}(Y_{1,n-1}(d))\rightarrow H^{2k-1}(\cH))\oplus \text{ker}(H^{2k-2}(D,\bQ(-1))\rightarrow H^{2k}(Y_{1,n-1}(d))),\]
  so that for $k\ge 3$:
  \[\Gr_F^k\Gr_{2k}^WH^{2k-1}(\cH)\subset \Gr_F^k\Gr_{2k}^WH^{2k-2}(D,\bQ(-1))=\Gr_F^{k-1}\Gr_{2k-2}^WH^{2k-2}(D).\]
  But by \Cref{prop:vanishing_pureweight_general_mu}, this vanishes for $k\ge 2$, which completes the proof.
\end{proof}
That we only need the requirement $k\ge 2$ in the last sentence implies that classes in $\Gr_F^2\Gr_{4}^WH^{3}(\cH(\mu))$ all come from $\Gr_F^2\Gr_{4}^WH^{3}(Y_{1,n-1}(d))$, which, in turn, is isomorphic to $\Gr_F^2\Gr_4^WH^3(F(U,n-2))^{\Gamma_1(d)}$ by \Cref{eq:ses_leray}.

When proving \Cref{prop:relations_special_case}, we will also need to make use of the following:
\begin{prop}\label{prop:odd_cohomology_three_nonzero}
  Suppose $\mu=(m_1,m_2,m_3,0^{n-3})$ then $\Gr_F^k\Gr_{2k}^WH^{2k-1}(\cH(\mu))=0$ for all $k\ge 3$.
\end{prop}
\begin{proof}
  As usual, we put $d=\text{gcd}(m_1,m_2,m_3)$. Of course if $n=3$ then there is nothing to prove (and even $H^3(\cH(\mu))$ vanshes as $\cH(\mu)$ is affine). On the other hand, the birational map given by \Cref{cor:birational_strata} actually furnish an isomorphism $M:\cH^{rt}(m_1,m_2,m_3)\cong\cH^{rt}(d,0,-d)$ of the  moduli spaces of differentials on curves (of compact type) with rational tails. When $d>1$, since $\cH(\mu)$ only represents the primitive component of the moduli space, the collision of all three points cannot happen (such boundary stratum will be contained in the component of rotation number $d$), so that $M$ extends to an isomorphism $\cH^{rt}(m_1,m_2,m_3)\cong\cH^{rt}(d,0,-d)$ is clear. For $d=1$ (and we replace $\cH^{rt}(d,0,-d)$ by $\cM_{1,2}^{rt}$), we view $M$ as an automorphism of $\cX_3$ as in the proof of \Cref{prop:vanishing_pureweight_general_mu}. Then the small $\Delta_{123}\subset\cX_n$ (where all three points collide) is contained in the closure of $\cH(m_1,m_2,m_3)$ whenever $d=1$. As an upshot, we see that the birational modification necessary to obtain $\cM_{1,3}^{rt}$ from $\cX_3$ is an isomorphism on $\cH^{rt}(m_1,m_2,m_3)$, so it is again isomorphic to $\cM_{1,2}^{rt}$ via $M$. (As an aside, note that this implies $\cH^{rt}(m_1,m_2,m_3)\setminus \Delta_{123}\cong \cM_{1,2}$, and the boundary divisors are pairwise disjoint.)

  Now, take $n\ge 4,\ \mu=(m_1,m_2,m_3,0^{n-3})$. First assume $d=1$, and take $M$ the matrix as in \Cref{cor:birational_strata} extending the matrix in $n=3$ case above. That is, the $i^{\text{th}}$ row is $e_i$ for $i\ge 3$ and the first two rows are, respectively, $\mu+e_3$ and $(a_1,a_2,a_3,0^{n-3})$ with $a_2m_1-a_1m_2=1$ and $a_1+a_2+a_3=1$. So, if $(E;\textbf{p})\in \cal{H}(\mu)$ with $\textbf{p}=(p_1,\ldots,p_n)$ and $\textbf{q}=(q_2,\ldots,q_n)=M\textbf{p}$ then $q_i=p_i$ for $i\ge 3$. The resulting birational map extends to an injective morphism $M:\cal{H}(\mu)\hookrightarrow \cM^{prt}_{1,n-1}$, where $\cM^{prt}_{1,n-1}$ is the partial compactification of $\cM_{1,n-1}$ obtained by allowing collision of $q_2$ with $q_i$ for $i\ge 3$, but no other collisions. The image of $\cH(\mu)$ is open in $\cM_{1,n-1}^{prt}$ with complement given by the union of ``collision'' divisors $D_{1,j}=M\{p_1=p_j\mid j\ge 2\}$ and $D_{2,j}=M\{p_2=p_j\mid j\ge 3\}$. Similarly, we will denote by $\delta_{2,j}$ the divisors in the complement $\cM_{1,n-1}^{prt}\setminus \cM_{1,n-1}$ obtained by the collision of $q_2$ with $q_j$ for $j\ge 3$. We will then show by induction $n$ that $\Gr_F^k\Gr_{2k}^WH^{2k-1}(X)=0$ for any $M(\cH(\mu))\subset X$ such that $\cM_{1,n-1}^{prt}\setminus X$ is divisorial and contains $\cup_{j\ge 3}D_{2,j}$.

  Observe that $\cM_{1,n-1}^{prt}\rightarrow \cM_{1,n-2}$ forgetting $q_2$ is a proper elliptic fibration; we choose $\delta_{2,3}$ to be the universal zero section (i.e. $q_3=p_3$ is the zero for each elliptic fiber). Then $p_1=-m_2q_2$ and $p_2=m_1q_2$, so that fiber-wise multiplication by $m_1$ defines an \'etale morphism $L_{m_1}:\cM_{1,n-1}^{prt}\rightarrow \cM_{1,n-1}^{prt}$ such that $L_{m_1}M(p_1,\ldots,p_n)=(m_1^2q_2,0,m_1q_4,\ldots,m_1q_n)$ lies in $\delta_{2,j}$ only if  $m_1q_2=q_4$. That is, $D_{2,j}=L_{m_1}^{-1}(\delta_{2,j})$ for each $j$. Consequently, if $\iota_{D_{i,j}}$ and $\iota_{\delta_{i,j}}$ are inclusions of the divisors $D_{i,j}$ and $\delta_{i,j}$, respectively, in $\cM_{1,n-1}^{prt}$ then $L_{m_1}^*\text{im}(\iota_{\delta_{2,j}})_*\subset \text{im}(\iota_{D_{2,j}})_*$ as a Hodge substructure of $H^*(\cM_{1,n-1}^{prt})$. Since $\{D_{2,j}\}_{j\ge 3}$ and $\{\delta_{2,j}\}_{j\ge 2}$ are both pairwise disjoint collection of divisors, it follows that $H^{2k-1}(\cM_{1,n-1}^{prt})/\left(\sum_{j\ge 2}\text{im}(\iota_{D_{2,j}})_*\right)$ is isomorphic to a quotient of
  \[H^{2k-1}(\cM_{1,n-1}^{prt})/\left(\sum_{j\ge 2}\text{im}(\iota_{\delta_{2,j}})_*\subset H^{2k-1}(\cM_{1,n-1})\right),\]
  so $\Gr_F^k\Gr_{2k}^WH^{2k-1}(\cM_{1,n-1}^{prt})/\left(\sum_{j\ge 2}\text{im}(\iota_{D_{2,j}})_*\right)$ vanishes for $k\ge 3$, and is given by the Getzler class for $k=2$. Then by the Gysin exact sequence argument \'a l\'a \Cref{cor:odd_cohomology_mi_isgcd}, we see that for $k\ge 3$,
  \[\Gr_F^k\Gr_{2k}^WH^{2k-1}\left(\cM_{1,n-1}^{prt}\setminus\bigcup_{j\ge 3}D_{2,j}\right)\subset \Gr_F^{k-1}\Gr_{2k-2}^WH^{2k-2}\left(\bigcup_{j\ge 2}D_{2,j}\right).\]Since each $D_{2,j}$ for $j\ge 4$ is isomorphic to the complement of the analogues of $D_{2,k}$'s for $\cH(m_1,m_2,m_3,0^{n-4})\subset \cM_{1,n-2}^{prt}$, and $D_{2,3}$ is isomorphic to the union of $Y_{1,n-2}(e)$ (for $e\mid m_1$), by the induction hypothesis and \Cref{prop:odd_cohomology_simplest_mu}, we have $\Gr_F^k\Gr_{2k}^WH^{2k-1}\left(\cM_{1,n-1}^{prt}\setminus\bigcup_{j\ge 3}D_{2,j}\right)=0$ for $k\ge 3$.

  Next, we excise each $D_{1,j}$ for $j\ge 3$ by the same Gysin exact sequence argument applied to $\cM_{1,n-1}^{prt}\setminus\bigcup_{j\ge 3}D_{2,j}$. Indeed, this again works by induction hypothesis since after $D_{2,j}$'s are already excised, $D_{1,j}$ for $j\ge 4$ are isomorphic to $\cH(m_1,m_2,m_3,0^{n-4})\cup D_{1,2}$ and $D_{1,3}$ is isomorphic to $\cH(m_2,-m_2,0^{n-3})$. Thus, we have $\Gr_F^k\Gr_{2k}^WH^{2k-1}(\cH(\mu)\cup D_{1,2})=0$ for $k\ge 3$. Finally, since $D_{1,2}\cong \cH(m_3,-m_3,0^{n-3})$, it also can be excised by the same Gysin exact sequence argument, which proves $\Gr_F^k\Gr_{2k}^WH^{2k-1}(\cH(\mu))=0$, as we wanted.

  If $d>1$, the proof is completely analogous. We replace the elliptic fibration $\cM_{1,n-1}^{prt}\rightarrow\cM_{1,n-2}$ by the elliptic fibration $Y_{1,n-1}^{prt}(d)\rightarrow Y_{1,n-2}(d)$, where in $Y_{1,n-1}^{prt}(d)$, the difference $q_1-q_3$ is $d$-torsion and we analogously allow the collision of $q_2$ with $q_j\ge 3$.
\end{proof}
Again, from the proof, it is clear that the classes in $\Gr_F^2\Gr_4^WH^3(\cH(\mu))$ all come from $\Gr_F^2\Gr_4^WH^3(F(U,n-2))^{\Gamma_1(d)}$.
\begin{rem}
  Of course if $d\coloneqq \text{gcd}(m_1,\ldots,m_n)\le 2$ then generic element in $\cH(d,-d)$ has a non-trivial automorphism (an involution), which kills off all the non-trivial cusp-forms of odd weight, as discussed in \cite{petersen_genus_one}. Then we still have the stronger vanishing: $\Gr_{2k}^WH^{2k}(\cH(m_1,\ldots,m_n))=0$ for $k\ne 0$. However, even for such strata (and even when $d=1$), the boundary can still have components that parameterize differentials in $\cH_{1,k}(a_1,\ldots,a_k)$ with $\text{gcd}(a_1,\ldots,a_k)\ge 3$. So, the stronger result on the surjectivity of the cycle-class morphism to the even cohomology ring of the compactification still seems unfeasible. However, for certain simpler signatures, like $\mu=(2,0^{n-2},-2)$, this stronger result should be true.
\end{rem}

\section{Tautological cohomology of open boundary strata}\label{sec:tautological_cohomology_boundary}
Suppose $\mu=(m_1,\ldots,m_n)$ with $\sum_im_i=0$ and $d\coloneqq \text{gcd}(m_1,\ldots,m_n)$. The aim of this section will be to show that the graded piece $Gr_F^kGr^W_{2k}H^{2k}(D_\Gamma^o)$ is trivial unless $k=0$ for each enhanced level graph on the stratum $\overline\cH(\mu)$ of differentials in genus one.

First we will deal with the (open) horizontal boundary divisor $D_h^o$.
\begin{lem}\label{lem:tautological_cohomology_horizontal_boundary}
  Suppose $D_h^o\subset \overline\cH(\mu)$ is the (open) horizontal boundary divisor, then $\Gr_{2k}^WH^{2k}(D_h^o)=0$ unless $k=0$ and $\Gr_{2k}^WH^{2k-1}(D_h^o)=0$ for $k>1$.
\end{lem}
\begin{proof}
  Note that $D_h^o\cong \cH_{0,n+2}(\mu\mid -1,-1)/S_2$, where the vertical line '$\mid$' is used to delineate the poles whose residues sum to 0 (i.e., the simple poles have opposite residues) and $S_2$ acts by symmetrizing the simple poles. Suppose the two simple poles are chosen to be 0 and $\infty$, then any differential $\omega$ can be written as $\prod_{i=1}^n(z-p_i)^{m_i}\frac{dz}{z}$. Then the condition that $\text{Res}_0(\omega)=-\text{Res}_\infty(\omega)$ gives $\prod_ip_i^{m_i}=1$ in $\bC^*$. In particular, $\cH_{0,n+2}(\mu\mid -1,-1)$ is an open subset of a subgroup $T_h$ of $(\bC^*)^n/\bC^*\cong (\bC^*)^{n-1}$. This subgroup $T_h$ is abstractly a union of $(n-2)$-dimensional tori $(\bC^*)^{n-2}$. Since the complement of $\cH_{0,n+2}(\mu\mid-1,-1)$ in $T_h$ is given by the restrictions of diagonals from $(\bC^*)^n/\bC^*$ to $T_h$, it is clear that the complement is a toral arrangement. Thus the lemma now follows from \cite[Theorem 3.8]{dupont_purity_torus_arrangement} or \cite[\S 2.2]{looijenga_M3_M31}.
\end{proof}
We note that the same argument also works if $D_\Gamma^\circ$ is the boundary stratum corresponding to a ``purely horizontal loop'' $\Gamma$. By a purely horizontal loop, we mean a level graph in genus 1 with only horizontal edges and no rational tails (so we have a cycle of horizontal edges). In this case, each vertex will again have two simple poles with opposite residues, so the same argument, putting the two poles as 0 and $\infty$ for each vertex, implies $D_\Gamma^\circ$ is a product of toral arrangement complements.

We will analyze the boundary strata represented by level graphs with separating edges in a case-by-case basis.
\subsection{Fibers of $\overline\cH_{1,n}(\mu)\rightarrow \overline\cM_{1,n}$}\label{subsection:multiscale_fibers}
Suppose $\Gamma$ is an enhanced level graph in genus one. Let us assume for simplicity that $\Gamma$ has no horizontal edges, and has $L$ levels below the top (so that $\text{codim}_{\overline\cH}D_\Gamma=L$). The aim of this subsection is to prove the following:
\begin{prop}\label{prop:fiber_arrangement_complement}
  A component of a fiber of $D_\Gamma^\circ\rightarrow \overline\cM_{1,n}$ is finitely covered by a complement of a hyperplane arrangement in some projective space. If $\Gamma$ has no vertex representing the stratum $\cal{H}_{1,k}(0^k)$ for some $k$ (e.g. if $\Gamma$ is of non-compact type) then the fiber component is a torus.
\end{prop}
Let us denote by $\delta_\Gamma$ the image of $D_\Gamma$ in $\overline{\cal{M}}_{1,n}$, and by $\delta_\Gamma^\circ$ its interior. Following the notations of \Cref{sec:boundary_correspondence}, the level-wise-product stack $B_\Gamma$ is related to $D_\Gamma$ via a finite correspondence. Thus the idea of the proof of the preceding proposition will be to analyze how a fiber of $B_\Gamma^\circ\rightarrow \delta_\Gamma^\circ$ (which is manifestly a hyperplane arrangement complement) changes under this finite correspondence.

\textbf{Observation:} $\Gamma$ has at most one holomorphic vertex (which will then represent a stratum $\cal{H}(0^k)$ for some $k$). As such, we claim that there can be at most one non-trivial condition imposed by the General Residue Condition (GRC). Indeed suppose $\ell$ is the highest level with non-trivial GRC. Then $\Gamma_{>\ell}$ has a connected component $\mathfrak{c}$ with no marked pole. If $\mathfrak{c}$ has a rational vertex then it cannot be local maximum -- it must have an upward pointing vertical edge. Thus, the only vertex on $\mathfrak{c}$ that can be a local maximum is a genus one vertex $\mathfrak{v}$ representing $\cal{H}(0^k)$ for some $k$ and all the rational tails have to parameterize differentials with unique double pole (along a vertical node) and holomorphic otherwise.\\
Then we claim that GRC is vacuous for any level $\ell'<\ell$. Indeed, suppose $v_1,\ldots,v_j$ are the vertices attached to the component $\mathfrak{c}$ via edges $e_i$, respectively (these edges all have enhancements 1, by the discussion above). Then each $v_i$ must have another pole other than $e_i$. If that pole is not marked then it forms an upward pointing vertical edge. Following along this edge, the local maximum will be rational (since the genus of $\Gamma$ is 1), so it will have a marked pole. Consequently, any connected component of $\Gamma_{>\ell'}$ will have a marked pole, so the GRC becomes vacuous, which proves our claim.\\

Now, we introduce some notations and setup for proving \Cref{prop:fiber_arrangement_complement}. Suppose $\Gamma$ has vertices $V(\Gamma)$ and edges $E(\Gamma)$, and $L+1$ levels. Then denote by $T_\Gamma\cong (\mathbb{C}^*)^{V(\Gamma)}$ the torus that rescales the differentials in each vertex individually and by $T_L\cong(\mathbb{C}^*)^{L+1}$ the torus that rescales each vertex on the same level simultaneously. Choosing a reference differential $\eta_v$ with prescribed zeros and poles on each vertex $v$, we can think of $(c_v)\in T_\Gamma$ as the tuple such that the collection of differentials $(c_v\eta_v)$ is compatible with the level structure of $\Gamma$ (though GRC is not yet imposed). Suppose the unique (if exists) GRC is imposed on the vertices $v_1,\ldots,v_j$ of level $\ell$, along the double poles represented by the lower half-edges $e_i^-$ of the edges $e_i$, respectively, attached to the component $\mathfrak{c}$ of $\Gamma_{>\ell}$ having no marked pole. Suppose each $\eta_{v_i}$ has residue $\rho_{v_i}$ at $e_i^-$. Then the GRC-compatible twisted differentials will then give a subvariety $X_\Gamma\subset T_\Gamma$ cut out by the single linear equation $\sum_i\rho_{v_i}c_{v_i}=0$. That is, for a fixed $(C;p_1,\ldots,p_n)\in \delta_\Gamma^\circ$, the fiber of $B_\Gamma^\circ\rightarrow \delta_\Gamma^\circ$ is isomorphic to $X_\Gamma/T_L$. Analogously, we will denote by $F_\Gamma$ the corresponding fiber of $D_\Gamma^\circ\rightarrow \delta_\Gamma^\circ$. Additionally, for each $i\in \{1,\ldots,j\}$, we will denote by $B_{v_i}\subset V(\Gamma)$ the collection of vertices contained in the component of $\Gamma - e_i$ that contains the vertex $v_i$ (here $\Gamma-e_i$ is the disconnected graph obtained by erasing the edge $e_i$). Note that that if $j\ge 1$ then $\Gamma$ is a tree, so $B_{v_i}$ is pairwise disjoint (and also disjoint from $\mathfrak{c}$).

A prong-matching to a vertical edge $e$, with enhancement $\kappa_e$, joining vertices $v^-$ (on the lower level) and $v^+$ (on the upper level) amounts to a choice of $\sigma_e$ such that $\sigma_e^{\kappa_e}=c_{v^-}/c_{v^+}$ (see \cite[Def. 5.6]{bcggm}). This defines the prong-matching cover $T_\Gamma'$ of $T_\Gamma$:
\[T_\Gamma'\coloneqq \{(c,\sigma)\in T_\Gamma\times (\mathbb{C}^*)^{E(\Gamma)}\mid \sigma_e^{\kappa_e}=c_{v^-}/c_{v^+}\text{ for all }e\in E(\Gamma)\}.\]
The torus $T_L$ admits a natural lift to $T_\Gamma'$, which we denote by $T_L'$ (this is the level rotation torus \cite[\S 6.3]{bcggm}). We will denote by $X_\Gamma'$ the pre-image of $X_\Gamma$ in $T_\Gamma'$. Then $X_\Gamma'/T_L'$ is the common finite covering $U_{\Gamma,\Gamma}$ of $B_\Gamma^\circ$ and $D_\Gamma^\circ$ introduced in \Cref{sec:boundary_correspondence}, localized to a single fiber of $D_\Gamma^\circ\rightarrow \delta_\Gamma^\circ$ (see \cite[\S 4]{cmz}). In particular, $X_\Gamma'/T_L'\rightarrow F_\Gamma$ is an unramified finite quotient by the isotropy group of the multi-scale differential.

Consequently, the following lemma completes the proof of \Cref{prop:fiber_arrangement_complement}.
\begin{lem}\label{lem:hyperplane_arrangement}
  Every component of $X_\Gamma'/T_L'$ is isomorphic to a complement of a hyperplane arrangement in some projective space.
\end{lem}
\begin{proof}
  Importing the notations from above, $X_\Gamma\subset T_\Gamma$ is cut out by the single linear equation $\sum_{i=1}^j\rho_{v_i}c_{v_i}=0$ and $X_\Gamma'$ is a finite unramified cover of $X_\Gamma$. In particular, if $j=0$ then $X_\Gamma=T_\Gamma$, so $X_\Gamma'/T_L'$, and thus also $F_\Gamma$, are both tori. If $j=1$, then $\delta_\Gamma^\circ$ is no longer a boundary stratum in $\overline{\cal{M}}_{1,n}$, but $X_\Gamma$ still equals $T_\Gamma$, and thus $F_\Gamma$ remains a torus.

  So, we focus only on the case $j\ge 2$. Denote by $p:T_\Gamma'\rightarrow (\mathbb{C}^*)^j,\,(c,\sigma)\mapsto (c_{v_1},\ldots,c_{v_j})$ the natural projection.  Put $H=\{\sum_{i=1}^j\rho_{v_i}c_{v_i}=0\}\subset (\bC^*)^j$, so that $X_\Gamma'=p^{-1}(H)$. Then we can define a section $\iota:(\bC^*)^j\rightarrow T_\Gamma'$ of $p$ as follows. Given $\lambda=(\lambda_1,\ldots,\lambda_j)\in (\bC^*)^j$, put $\iota(\lambda)=(c,\sigma)\in T_\Gamma'$ so that if $v\in B_{v_i}$ for some $i$ then $c_v = \lambda_i$ and $\sigma_{e_i}=\lambda_i$. For all other coordinate components of $(c,\sigma)\in T_\Gamma'$, we put $c_v=1$ and $\sigma_e=1$. Note that for every edge $e\in E(\Gamma)$, the relation $\sigma_e^{\kappa_e}=c_{v^-}/c_{v^+}$ holds, so the morphism $\iota$ is well defined, and can easily be checked to be a section of $p$.

  Consequently, we have a splitting $T_\Gamma'\cong (\bC^*)^j\times \text{ker}(p)$, and thus $X_\Gamma'\cong H\times\text{ker}(p)$. And since all $v_1,\ldots,v_j$ lie on the same level $\ell$, we have $A_j\times \bC^*\cong H\subset(\bC^*)^j\cong (\bC^*)^j/\bC^* \times \bC^*$ for some linear subspace $A_j\subset (\bC^*)^j/\bC^*$ (and thus $A_j$ is a hyperplane arrangement complement). The action of level rotation torus $T_L'$ on $X_\Gamma'\cong A_j\times (\bC^*\times \text{ker}(p))$ thus gives the splitting
  \[X_\Gamma'/T_L'\cong A_j \times ((\bC^*\times \text{ker}(p))/T_L')\]
  where $((\bC^*\times \text{ker}(p))/T_L')$ is again a torus. This completes the proof of the lemma.
\end{proof}
\begin{rem}
  The inclusion of horizontal edges does not really change th discussion of prong-matchings. So the preceding lemma, as well as \Cref{prop:fiber_arrangement_complement} remains true for any enhanced level graph $\Gamma$ in genus one.
\end{rem}
\begin{rem}\label{rem:stratified_fibration}
  In the proof of \Cref{prop:fiber_arrangement_complement}, the only place where exact nature of the curve enters the picture is in choosing the reference differentials $\eta_v$ for each component $v\in V(\Gamma)$. In particular, in the non-trivial GRC equation $\sum_{i=1}^j\rho_{v_i}c_{v_i}$ we wrote above, if $\rho_{v_i}=0$ then the topology of $X_\Gamma'/T_L'$ can change. Thus, we can stratify $\delta_\Gamma^\circ=\sqcup_tS_\Gamma^t$, where $S_\Gamma^t$ consists of $(C;p_1,\ldots,p_n)\in \delta_\Gamma^\circ$ such that exactly $t$ of the $\rho_{v_i}$'s are 0, such that $U_{\Gamma,\Gamma}\rightarrow \delta_\Gamma^\circ$ restricted to $S_\Gamma^t$ is analytically locally trivial fiber bundle. In particular, if GRC is vacuous then $U_{\Gamma,\Gamma}\rightarrow\delta_\Gamma^\circ$ itself is analytically locally trivial.
\end{rem}
\subsection{Boundary strata parameterizing curves of compact type}\label{subsection:compact_type}
Let us assume $\Gamma$ is a tree, that is, the corresponding open boundary stratum $D_\Gamma^o$ parameterizes multi-scale differentials on a curve of compact type. We denote by $D_\Gamma$ its closure in $\overline\cH(\mu)$ and by $\delta_\Gamma^o$ (resp. $\delta_\Gamma$) the image of $D_\Gamma^o$ (resp. $D_\Gamma$) under the forgetful morphism $\tau:\overline\cH(\mu)\rightarrow\overline\cM_{1,n}$.
\begin{lem}
  Suppose $\Gamma$ as above has exactly one vertex on each level. Then $\tau_{D_\Gamma^o}:D_\Gamma^o\rightarrow \delta_\Gamma^o$ is an isomorphism.
\end{lem}
\begin{proof}
  By \cite[Lemma 12]{Devkotacohomology}, any twisted differential compatible with the enhanced level graph $\Gamma$ has unique prong-matching equivalence class. On the other hand, since an equivalence class of multi-scale differentials only captures information up to the action of the level rotation torus, and each level of $\Gamma$ has exactly one vertex, it is clear that the fiber of $D_\Gamma^o\rightarrow \delta_\Gamma^o$ is 0-dimensional, so the morphism is one-to-one, as we wanted.
\end{proof}
\begin{rem}
  As mentioned right after Lemma 12 in \cite{Devkotacohomology}, the proof of the preceding lemma goes through even if $\Gamma$ has separating horizontal edges, as long as $\Gamma$ is still of compact type and each level by itself is connected (that is, if there are multiple vertices in the same level then any two of them are connected by a sequence of horizontal edges). In fact, the proof also goes through even when (at most) one of the levels (say $\ell$) is disconnected with two components, as long as the two components as long as they are GRC-constrained (so that the differentials on the two components cannot be rescaled independently). This is because as discussed in the previous subsection, these two components are connected to a component $\mathfrak{c}$ of $\Gamma_{>\ell}$ via edges of enhancements one.
\end{rem}
In general, if $\Gamma$ is a enhanced level graph of compact type in genus 1 then following along the lines of the proof of \cite[Prop. 14]{Devkotacohomology}, we can conclude (as a consequence of the preceding lemma and the remark that follows) that the morphism $\tau|_{D_\Gamma}: D_\Gamma\rightarrow\delta_\Gamma$ has connected fibers. Indeed, if $\Lambda$ is a degeneration of $\Gamma$ that keeps the underlying dual graph fixed and each level by itself is connected (or at most one level has two GRC-constrained components) then each component of a fiber of $\tau|_{D_\Gamma}$ must admit a degeneration to the corresponding fiber of $\tau|_{D_\Lambda}$. But the latter is a point, so the conclusion follows.

Now, from the discussion of \Cref{rem:stratified_fibration}, we have that $D_\Gamma^o$ is finitely covered by a stratified fiber bundle $U_{\Gamma,\Gamma}\rightarrow \delta_\Gamma^o$ whose fibers are connected hyperplane arrangement complements. Adapting the notations of \Cref{rem:stratified_fibration}, we have the stratification $\delta_\Gamma^\circ=\sqcup_tS_\Gamma^t$, where $S_\Gamma^t$ is defined by the vanishing of the residue on a double pole on $t$ distinct rational components. Each such residue condition defines a linear codimension one subvariety of $\cal{H}_{0,k}\cong M_{0,k}$: write the differential as $\omega=\prod_i(z-\alpha_i)^{m_i}dz$ with the residueless double pole at $\infty$, then imposing $\text{res}_\infty(\omega)=0$ gives a linear condition $\alpha_i$ (in particular, it is again a hyperplane complement in $\mathbb{P}^{k-4}$). So if $U_{\Gamma,\Gamma}^t\subset U_{\Gamma,\Gamma}$ is the fiber bundle when restricted to $S_\Gamma^t$ then the triviality of $\Gr_F^k\Gr_{2k}^WH^{2k}(U_{\Gamma,\Gamma}^t)$ for $k\ne 0$ follows from the next proposition. So, to conclude the same for $U_{\Gamma,\Gamma}$ (and thus for $D_\Gamma^\circ$), it is thus enough prove that the fundamental classes of (the closures of) $U_{\Gamma,\Gamma}^t$ are trivial. But this is clear since they are all pullback of subvarieties of $B_\Gamma^\circ$ defined by residue conditions, which are tautological (and thus trivial since genus is $\le 1$) by \cite[Prop. 8.3]{cmz}.
\begin{prop}\label{prop:pure_weight_torus_bundle}
  Suppose $X$ and $Y$  are smooth Deligne-Mumford stacks with quasi-projective coarse moduli spaces and $f:X\rightarrow Y$ is a locally trivial fibration (in analytic topology) whose fiber is a hyperplane arrangement complement $B_0$ in a projective space. Then for each $m$, we have a surjective homomorphism of the pure weight cohomologies: $W_mH^m(Y)\rightarrow W_mH^m(X)$.
\end{prop}
\begin{proof}
  We look at the Leray spectral sequence
  \[E_2^{p,q}=H^p(Y,R^qf_*\bQ)\Longrightarrow H^{p+q}(X,\bQ).\]
  Since $f$ is locally trivial with fiber a hyperplane arrangement complement $A_0$, the direct images $R^qf_*\bQ$ are all locally constant and underlie a variation of the pure Hodge structure of weight $2q$, isomorphic to the cohomology of $B_0$ (see, e.g., \cite{arnold_hyperplane_arrangement, shapiro_hyperplane_arrangement}). By the Main Theorem of \cite{peters_saito_2012} (see also \cite[Cor. 3.5, Thm 3.7]{peters_saito_2012}), we see that the lowest weight piece of the mixed Hodge structure of $E_2^{p,q}=H^p(Y,R^qf_*\bQ)$ has weight at least $p+2q$. Since the differentials on each page of Leray spectral sequence are strict with respect to the mixed Hodge structures, we see by induction on $r$ that $E_r^{p,q}$ also has the mixed Hodge structure with weight at least $p+2q$ for each $r\ge 2$ (and thus also for $r=\infty$). In particular, since
  \[H^m(X,\bQ)\cong \bigoplus_{p+q=m}E_\infty^{p,q},\] the lowest weight component $W_mH^m(X,\bQ)$ can only have contribution coming from $E_\infty^{m,0}$:
  \[W_mH^m(X,\bQ)\cong W_mE_\infty^{m,0}.\]
  The spectral sequence is obviously a first-quadrant spectral sequence, so $\text{ker}(d_r^{p,0})=E_r^{p,0}$ for all $r\ge 2$ and $p$, it follows that $E_\infty^{m,0}$ is a quotient of $E_2^{m,0}=H^m(Y,f_*\bQ)=H^m(Y,\bQ)$. Consequently, $W_mH^m(X)$ is a surjective image of $W_mH^m(Y)$, as we wanted.
\end{proof}
As a corollary, we can also prove the vanishing result, allowing a horizontal loop:
\begin{cor}
  Suppose $\Gamma$ is an enhanced level graph with only separating edges or a purely horizontal loop. Then $\Gr_F^k\Gr_{2k}^WH^{2k}(D_\Gamma^o)=0$ for $k\ne 0$.
\end{cor}
By a ``purely horizontal loop'', we mean a cycle in the graph $\Gamma$ consisting of only horizontal edges. In this case, we will get a stronger result that $\Gr_{2k}^WH^{2k}(D_\Gamma^o)=0$.
\begin{proof}
  The preceding proposition and the discussion before that already proves the statement for $\Gamma$ of compact type. So we assume $\Gamma$ has a purely horizontal loop. Since the genus is one, it has exactly one such loop. Smoothing the loop gives an enhanced level graph $\Gamma'$ of compact type in the same stratum of differentials (so $D_{\Gamma}\subset D_{\Gamma'}$). In particular, the story of the prong-matchings remain unchanged, since they are only present on a vertical edge. Consequently, $D_\Gamma\rightarrow \delta_\Gamma$ still has a connected fiber, so that $D_\Gamma^o\rightarrow \delta_\Gamma^o$ is again a finitely covered by a stratified locally trivial fibration with hyperplane arrangement complement fibers. And for $\delta_{\Gamma}^o\subset \delta_{\Gamma'}$, that $\Gr_{2k}^WH^{2k}(\delta_\Gamma^o)=0$ follows from \Cref{lem:tautological_cohomology_horizontal_boundary}. Thus, an application of \Cref{prop:pure_weight_torus_bundle} for each stratum of $\delta_\Gamma^\circ$ completes the proof.
\end{proof}

\subsection{Level graphs with no rational tails}\label{subsection:no_rational_tails}
In this subsection, we will assume $\Gamma$ is an enhanced level graph in genus 1 of non-compact type with no rational tails and purely horizontal loops (we allow $\Gamma$ to have a horizontal edge if it is part of a loop not contained in one level). In particular, each vertex in $\Gamma$ represents a stratum of differentials in genus 0 with no non-trivial residue conditions and is attached to two distinct edges. Note that for the horizontal edge connecting two different edges, the two ends will have opposite residues. But this residue condition will not appear when each vertex is viewed independently, and thus only serves to restrict any possible relative scaling between the differentials on the two components. We denote by $B_\Gamma$ the levelwise product of the (closed) generalized strata of differentials (in the sense of \cite[\S 4]{cmz}), and by $B_\Gamma^o$ its interior, parameterizing multi-scale differentials whose level graphs do not degenerate further. Similarly, we denote by $\cH_\Gamma$ (resp. $\overline\cH_\Gamma$) the product $\prod_{v\in V(\Gamma)}\cH_v$ (resp. $\prod_{v\in V(\Gamma)}\overline\cH_v$) of the strata of differentials represented by each vertex of $\Gamma$. Note that there is a natural morphism $B_\Gamma\rightarrow \overline\cH_\Gamma$, which is surjective since the global residue condition (GRC) is vacuous, as all the vertices are of genus 0 (and remain genus 0 under any horizontal undegeneration). Additionally, we denote by $M_\Gamma$ (resp. $\overline{M}_\Gamma$) the product $\prod_{v\in V(\Gamma)}M_v$ (resp. $\prod_{v\in V(\Gamma)}\overline{M}_v$) of the moduli spaces of genus 0 curves represented by each vertex of $\Gamma$. In particular, $\cH_\Gamma=M_\Gamma$ and $\overline\cH_\Gamma\rightarrow \overline{M}_\Gamma$ is birational. Further, through Kapranov's construction, we have a birational morphism $\overline{M}_\Gamma\rightarrow \mathbb{P}_\Gamma\coloneqq \prod_{v\in V(\Gamma)}\mathbb{P}^{n_v}$ to the product of projective spaces of appropriate dimensions. Note that for each vertex $v\in V(\Gamma)$, we choose the two edges to represent the points $0$ and $\infty$ in $\bP^1$. Then $\bP_\Gamma$ naturally contains an open subset isomorphic to the torus $\prod_{v\in V(\Gamma)}(\bC^*)^{n_v}$ whose preimage in $B_\Gamma$ consists of the open locus where the marked legs do not collide with any of the edges.

We will use the finite morphisms $c_\Gamma:D_\Gamma^s\rightarrow D_\Gamma$ and $p_\Gamma:D_\Gamma^s\rightarrow B_\Gamma$ introduced in \Cref{sec:boundary_correspondence} to import the information from $B_\Gamma$ to $D_\Gamma$. These finite morphisms are branched only along the boundaries $D_\Gamma\setminus D_\Gamma^o$ and $B_\Gamma\setminus B_\Gamma^o$. Let us denote by $f:D_\Gamma^s\rightarrow \mathbb{P}_\Gamma$ the proper morphism obtained by composing $p_\Gamma$ with the aforementioned natural morphism $B_\Gamma\rightarrow \mathbb{P}_\Gamma$. Then via Stein factorization, there is a normal projective stack $\overline{X}_\Gamma$, a finite morphism $g:\overline{X}_\Gamma\rightarrow \mathbb{P}_\Gamma$ and a fibration $h:D_\Gamma^s\rightarrow \overline{X}_\Gamma$ with connected fibers, such that $f=g\circ h$.
\begin{lem}\label{lem:unramified_torus}
  The finite morphism $g:\overline{X}_\Gamma\rightarrow \mathbb{P}_\Gamma$ is unramified over the torus $\prod_{v\in V(\Gamma)}(\bC^*)^{n_v}$.
\end{lem}
\begin{proof}
  We check this by proving that $p_\Gamma:D_\Gamma^s\rightarrow B_\Gamma$ is unramified over the boundary divisors of $B_\Gamma$ that remain divisors in $\mathbb{P}_\Gamma$ and intersect the torus $\prod_{v\in V(\Gamma)}(\bC^*)^{n_v}$ non-trivially. Such boundary divisors of $B_\Gamma$ are represented by level graphs $\Lambda$ obtained via degeneration of $\Gamma$ colliding two marked legs. This leads to exactly one extra edge, attached to the new rational tail, which is either contained in the same level as the degenerating vertex (thereby giving a horizontal degeneration) or lies on the neighboring level and is the only vertex on that level. The horizontal degeneration does not change the prong-matching data, so $p_\Gamma$ is obviously unramified over the former. In case of the latter, since the new rational tail is the only vertex in its level, we can use the prong rotation to readjust the prong-matchings of this new edge arbitrarily, while not disturbing the prong-matching equivalence classes of the rest. This involves an argument similar in spirit to that of \cite[Lemma 12]{Devkotacohomology}; see also \Cref{claim:equal_prong_matchings} in the next subsection. In particular, we conclude that the number of prong-matching equivalence classes remains unchanged under such a degeneration sprouting a rational tail. Consequently, $p_\Gamma$ remains unramified over such locus, as we wanted.
\end{proof}
As a consequence, we can prove the vanishing of $\Gr_{2k}^WH^{2k}(D_\Gamma^o)$ whenever $k\ne 0$, where $\Gamma$ is a genus one enhanced level graph with no rational tail or a purely horizontal loop. Indeed, the $h$-image of $p_\Gamma^{-1}(B_\Gamma^o)$ in $\overline{X}_\Gamma$ is contained in an open subset $T_\Gamma\subset \overline{X}_\Gamma$ that is \'etale over the torus $\prod_{v\in V(\Gamma)}(\bC^*)^{n_v}$. In particular, $T_\Gamma$ is again a torus isogeneous to $\prod_{v\in V(\Gamma)}(\bC^*)^{n_v}$, so $\Gr_{2k}^WH^{2k}(h(p_\Gamma^{-1}(B_\Gamma^o)))=0$ for $k\ne 0$ since $h(p_\Gamma^{-1}(B_\Gamma^o))$ is a Zariski-open subset of $T_\Gamma$. Now, since the restricted fibration $p_\Gamma^{-1}(B_\Gamma^o)\rightarrow h(p_\Gamma^{-1}(B_\Gamma^o))$ is a torus fibration (by the discussion of \Cref{subsection:multiscale_fibers}, since GRC is vacuous), the application of \Cref{prop:pure_weight_torus_bundle} proves the vanishing of $\Gr_{2k}^WH^{2k}(D_\Gamma^o)$.

\subsection{General level graphs}\label{subsection:general_graphs}
Now, we allow $\Gamma$ to have also rational tails (but it nonetheless is of non-compact type). First, we assume that $\Gamma$ is such that each vertex on a rational tail lies on a level that by itself is connected. As before, we allow horizontal edges connecting two distinct vertices, but not a purely horizontal loop. Then by replacing each branch of rational tails by marked legs of appropriate order on the vertex the branch of rational tails starts, we get a new level graph $\Lambda$ of non-compact type (in a stratum with presumably different signature, but still in genus one) that has no rational tails. Then adapting similar argument to that of \cite[Lemma 12]{Devkotacohomology}, we have the following:
\begin{claim}\label{claim:equal_prong_matchings}
  Suppose $\Gamma$ and $\Lambda$ are as above. Then the number of equivalence classes of prong-matchings compatible with $\Gamma$ coincides with the number of equivalence classes of prong-matchings compatible with $\Lambda$.
\end{claim}
\begin{proof}
  Because the horizontal edges do not change the prong-matchings, we can as well smooth the horizontal edges and assume $\Gamma$ (and thus also $\Lambda$) has only vertical edges. We then proceed by induction on the total number of vertices on the branches of rational tails. Of course, when this number is 0, $\Gamma=\Lambda$, so the base case is vacuous. In general, $\Gamma$ will have rational tails. In particular, it will also have a leaf vertex $v$ (i.e., a vertex that is only connected to exactly one other vertex $v_0$ via exactly one edge $e$). Let $v$ is at level $i$ and $v_0$ is at level $j$, and without loss of generality, assume $i>j$. Erasing the edge $e$ and replacing the corresponding half edge on $v_0$ by a marked leg of appropriate order, we obtain a new level graph $\Gamma_0$ with one fewer level. By induction, it is enough to show that $\Gamma$ and $\Gamma_0$ will have same number of prong-matching equivalence classes.

  Suppose $\Gamma$ has $L+1$ levels (so $L$ level passages) so that $\Gamma_0$ has $L$ levels. For simplicity, we will abuse the notation and identify the edges in $\Gamma_0$ with the corresponding edges in $\Gamma$, so that $E(\Gamma)=E(\Gamma_0)\cup \{e\}$. Analogously, we will also abuse the notation for the levels: if $0,\ldots,-L$ are the levels in $\Gamma$ then we will denote the levels in $\Gamma_0$ by $0,\ldots,i+1,i-1,\ldots,-L$, so that level rotation groups can also be related as $R_{\Gamma}=R_{\Gamma_0}\times \bZ(i\rightarrow i-1)$. Here, we are denoting by $\bZ(i\rightarrow i-1)$ the prong-rotation of the level passage between levels $i$ and $i-1$, and are identifying the prong-rotation of $(i+1\rightarrow i)$'th level passage in $\Gamma$ with that of $(i+1\rightarrow i-1)$'th level passage in $\Gamma_0$.

  It will then be enough to show that two collections $(a_f)_{f\in E(\Gamma)}$ and $(a_f')_{f\in E(\Gamma)}$ of prong-matchings on the edges in $E(\Gamma)$ are equivalent under the action of $R_\Gamma$ if and only if the corresponding collections $(a_f)_{f\in E(\Gamma_0)}$ and $(a_f')_{f\in E(\Gamma_0)}$ are equivalent under the action of $R_{\Gamma_0}$. In the forward direction, we suppose the two collections differ by the action of $(k_0,\ldots,k_{-i-1},k_{-i},k_{-i+1},\ldots,k_{L-1})\in\mathbb{Z}^L$. Then since the edges crossing the passage from level $i+1$ to $i$ are exactly the edges crossing the passage from $i$ to $i-1$ (in addition to $e$), we have $(k_0,\ldots,k_{-i-1}+k_{-i},k_{-i+1},\ldots,k_{L-1})\in \bZ^{L-1}\cong R_{\Gamma_0}$ will exactly turn $(a_f)_{f\in E(\Gamma_0)}$ to $(a_f')_{f\in E(\Gamma_0)}$ in $\Gamma_0$.

  Conversely, suppose $(k_0,\ldots,k_{-i-1},k_{-i+1},\ldots,k_{L-1})\in \bZ^{L-1}\cong R_{\Gamma_0}$ turns $(a_f)_{f\in E(\Gamma_0)}$ to $(a_f')_{f\in E(\Gamma_0)}$. Then no matter what $a_e,a_e'\in \bZ/(\kappa_e)$ are, (after choosing explicit integer representative for $a_e,a_e'$), putting $k_{-i}\coloneqq a_e'-a_e$, we see that $(k_0,\ldots,k_{-i-1}-k_{-i},k_{-i},k_{-i+1},\ldots,k_{L-1})\in R_\Gamma$ will turn $(a_f)_{f\in E(\Gamma)}$ to $(a_f')_{f\in E(\Gamma)}$.
\end{proof}
With this claim at hand, we can prove the triviality of $\Gr_{2k}^WH^{2k}(D_\Gamma^\circ)$ for any enhanced level graph $\Gamma$ of non-compact type in genus one. Since we have already dealt with it, we can assume $\Gamma$ has no purely horizontal loops. Then for any such level graph $\Gamma$, we consider a degeneration $\Lambda$ that has the same underlying dual graph as $\Gamma$ but each level by itself is connected. Then, following the notations in \Cref{subsection:no_rational_tails}, we still look at the morphism $f:D_\Lambda^s\rightarrow \bP_\Lambda$, which is now generically finite. Indeed, the morphism $B_\Lambda\rightarrow \overline\cH_\Lambda$ is now an isomorphism, so $B_\Lambda\rightarrow \bP_\Lambda$ is birational. Then as in \Cref{subsection:no_rational_tails}, we consider the Stein factorization $D_\Lambda^s\xrightarrow{h} \overline{X}_\Lambda\xrightarrow{g} \bP_\Lambda$, where $g$ is finite and $h$ is birational (with the exceptional divisors contained in the boundary of $D_\Lambda^s$). Then analogously, we can conclude that $g$ is unramified over a torus $\prod_{v\in V(\Lambda)}(\bC^*)^{n_v}$ (for the vertices that are leaves, we can choose the unique node and any other marked leg as 0 and $\infty$). Consequently, this realizes $p_\Lambda^{-1}(B_\Lambda^o)$ as an open subset of a torus isogeneous to $\prod_{v\in V(\Lambda)}(\bC^*)^{n_v}$. This immediately allows us to conclude the vanishing of $\Gr_{2k}^WH^{2k}(D_\Lambda^o)$ for $k\ne 0$.

With this, we can now upgrade this conclusion to a general vertical graph $\Gamma$ as we did in \Cref{subsection:compact_type}. Indeed, if $\Lambda$ is as above then the images $\delta_\Gamma$ and $\delta_\Lambda$, respectively, of $D_\Gamma$ and $D_\Lambda$, coincide in $\overline{M}_{1,n}$. And every connected component of a fiber of $D_\Gamma\rightarrow \delta_\Gamma$ must admit a degeneration to a component of the corresponding fiber of $D_\Lambda\rightarrow \delta_\Lambda=\delta_\Gamma$ (and the latter morphism is finite over $\delta_\Lambda^o=\delta_\Gamma^o$). Consequently, if $D_\Gamma\rightarrow \widetilde{\delta}_\Gamma\rightarrow\delta_\Gamma$ is the Stein factorization (with $\widetilde{\delta}_\Gamma^o$ the preimage of $\delta_\Gamma^o$ in $\widetilde{\delta}_\Gamma$) then $D_\Lambda^o$ dominates $\widetilde{\delta}_\Gamma^o$. So, we have the vanishing of $\Gr_{2k}^WH^{2k}(\widetilde{\delta}_\Gamma^o)$ for $k>0$. Thus, to finally get the vanishing of $\Gr_{2k}^WH^{2k}(D_\Gamma^o)$ for $k>0$, we apply \Cref{prop:pure_weight_torus_bundle} -- again by the discussion in \Cref{subsection:multiscale_fibers}, the morphism $D_\Gamma^o\rightarrow \widetilde{\delta}_\Gamma^o$ is a torus bundle. Thus, we have proven:
\begin{prop}\label{prop:tautological_cohomology_general_boundary}
  If $\Gamma$ is an enhanced level graph on $\overline\cH_{1,n}(\mu)$ then $\Gr_F^k\Gr_{2k}^WH^{2k}(D_\Gamma^\circ)$ vanishes unless $k=0$.
\end{prop}
\begin{rem}
  When $\Lambda$ is of noncompact type and is such that each level by itself is connected (or has at most one level with two GRC-constrained components) then above discussion (especially \Cref{lem:unramified_torus}) actually implies that $\Gr_{2k}^WH^{2k-1}(D_\Lambda^o) = 0$ for $k\ge 2$. Indeed, $p_\Lambda^{-1}(B_\Lambda^o)$ is an open subset of a torus, and the complement gives a toral arrangement (since that is true for the image in $\bP_\Lambda$). Consequently, the vanishing of $\Gr_{2k}^WH^{2k-1}(D_\Lambda^o)$ for $k\ge 2$ follows from \cite[Theorem 3.8]{dupont_purity_torus_arrangement} or \cite[\S 2.2]{looijenga_M3_M31}.
\end{rem}
Unfortunately, when the image of $D_\Lambda^\circ$ in $\overline\cM_{1,n}$ is of strictly lower dimension then \Cref{prop:pure_weight_torus_bundle} is not sufficient to conclude the vanishing of $\Gr_F^k\Gr_{2k}^WH^{2k-1}(D_\Lambda^o)$ for $k\ge 3$. Of course if the genus one vertex of $\Lambda$ represents a stratum for which we have not proven the vanishing of $\Gr_F^k\Gr_{2k}^WH^{2k-1}$, then we will not be able to conclude the same vanishing for $D_\Lambda^\circ$. But also when the genus one vertex of $\Lambda$ is as we want (or $\Lambda$ is of non-compact type), the conclusion we want does not follow immediately from \Cref{prop:pure_weight_torus_bundle}.

We will thus restrict to $\mu=(m_1,m_2,m_3,m_4,0^{n-4})$ case, and prove the vanishing of $\Gr_F^k\Gr_{2k}^WH^{2k-1}$ for the boundary strata relevant for proving \Cref{prop:relations_special_case}. In this case, we will prove the following:
\begin{lem}\label{lem:trivial_monodromy}
  Suppose $\Lambda$ is an enhanced level graph defining a boundary stratum $D_\Lambda\subset\overline\cH_{1,n}(\mu)$ for $\mu=(m_1,m_2,m_3,m_4,0^{n-4})$, and $D_\Lambda\xrightarrow{\overline{\phi}} \widetilde{\delta}_\Lambda\rightarrow \delta_\Lambda\subset\overline\cM_{1,n}$ is the Stein factorization as above. Then $\phi=\overline{\phi}|_{D_\Lambda^\circ}:D_\Lambda^\circ\rightarrow \widetilde{\delta}_\Lambda^\circ$ is a torus bundle and the local systems $R^k\phi_*\bQ$ are trivial for all $k$.
\end{lem}
\begin{proof}
  If $D_\Lambda$ is reducible, we choose one component and continue to denote it by $D_\Lambda$ for brevity. That $\phi$ is a torus bundle is then possible because in this case, the (unique if exists) non-trivial GRC can intertwine at most two vertices. Indeed, following the notations of \Cref{subsection:multiscale_fibers}, if $\sum_{i=1}^j\rho_{v_i}c_{v_i}$ is the non-trivial GRC that we wrote in that subsection with all $v_i$ on level $\ell$, then each $v_i$ must have at least one another pole $p_{v_i}$. (Otherwise the unique double pole on $v_i$ would automatically be residueless ($\rho_{v_i}=0$), so it drops out from the GRC equation.) But then since $v_i$ has genus 0, it must also have a non-trivial zero $z_{v_i}$. Now, suppose $e_i$ is the edge connecting $v_i$ to the component with no marked pole above level $\ell$. Then if $\Lambda-e_i$ is the graph obtained by deleting the edge $e_i$, the component $B_{v_i}$ of the graph containing $v_i$ must contain a marked pole and a marked zero. Indeed, if $p_{v_i}$ is not marked then we can move along the edge $p_{v_i}$ is part of until we get to a local maximum which must contain a marked pole. Similarly, if $z_{v_i}$ is not marked the we can move along the edge it is a part of until we get to a local minimum which must contain a marked zero. But we have only four non-tivial entries on $\mu$, so $j\le 2$. In fact, if $j=2$ then $\mu=(d_1,d_2,-d_1,-d_2,0^{n-4})$.

  Thus, in the proof of \Cref{lem:hyperplane_arrangement}, we have $X_\Lambda'/T_L'\cong A_2\times ((\bC^*\times\text{ker}(p))/T_L')$, with $A_2\subset (\bC^*)^2/\bC^*$ just a point, so $X_\Lambda'/T_L'$ is a (union of) torus. Since $U_{\Lambda,\Lambda}\rightarrow D_\Lambda^\circ$ is finite unramified, it follows that the image of $X_\Lambda'/T_L'$ in $D_\Lambda^\circ$ is also a (union of) torus. Thus, by the discussion of \Cref{rem:stratified_fibration}, $\phi:D_\Lambda^\circ\rightarrow \widetilde{\delta}_\Lambda^\circ$ is a torus bundle local analytically (note that since $v_1$ and $v_2$ each have exactly two poles, $\rho_{v_i}=0$ independently is not possible by \cite[Lemma 3.6]{bcggm_ivc}). Let's say the torus has dimension $s$. Note that the torus fiber is constructed explicitly via tori that manifestly act on multi-scale differentials by rescaling. So, $\phi$ is actually a principal $(\bC^*)^s$-bundle. Consequently, the monodromy action is trivial (since the structure group is path-connected, see, e.g., discussion in \cite[\S 2]{rollenske_dolbeault_cohomology}) which proves the lemma.
\end{proof}
With this, we can now prove the vanishing of $\Gr_F^k\Gr_{2k}^WH^{2k-1}$ for the boundary strata relevant to proving \Cref{prop:relations_special_case}.
\begin{cor}\label{cor:graded_odd_cohomology_boundary_strata}
  Suppose $\Lambda$ is an enhanced level graph defining a boundary stratum $D_\Lambda\subset\overline\cH_{1,n}(\mu)$, where $\mu=(m_1,m_2,m_3,m_4,0^{n-4})$ with $|m_i|\le d\coloneqq \text{gcd}(m_1,m_2,m_3,m_4)$ for some $i$. Then $\Gr_F^k\Gr_{2k}^WH^{2k-1}(D_\Lambda^o)=0$ for $k\ge 3$.
\end{cor}
Of course, if $\Lambda$ has no genus 1 vertex then the vanishing holds for $k\ge 2$ and for entire weight-graded piece without any restriction on $\mu$.
\begin{proof}
  We continue using the notations from \Cref{lem:trivial_monodromy}. By the preceding lemma, we see that $R^k\phi_*\bQ$ are all constant local systems underlying a pure VHS of weight $2k$. And by the Leray spectral sequence, $E_2^{p,q}=H^p(\widetilde{\delta}_\Lambda^\circ)\otimes H^q((\bC^*)^s)$ surjects onto $E_\infty^{p,q}$, and $H^p(\widetilde{\delta}_\Lambda^\circ)\otimes H^q((\bC^*)^s)$ has Hodge structures with weight $\ge p+2q=k+q$. That is, $\Gr^W_{2k}H^{2k-1}(D_\Lambda^\circ)\cong \bigoplus_{p+q=k}E_\infty^{p,q}$ is a surjective image of
  \[\Gr_{2k-2}^WH^{2k-2}(\widetilde{\delta}_\Lambda^\circ)\otimes H^1((\bC^*)^s)\oplus \Gr_{2k}^WH^{2k-1}(\widetilde{\delta}_\Lambda^\circ).\]
  Now, if $\Lambda$ has one genus one vertex, it is of compact type, so that $\delta_\Lambda^\circ=\widetilde{\delta}_\Lambda^\circ$, and also both $\Gr_F^{k-1}\Gr_{2k-2}^WH^{2k-2}(\widetilde{\delta}_\Lambda^\circ)$ and $\Gr_F^{k}Gr_{2k}^WH^{2k-1}(\widetilde{\delta}_\Lambda^\circ)$ are trivial for $k\ge 3$ by the discussion of \Cref{subsection:compact_type}. On the other hand, if all vertices of $\Lambda$ have genus 0, $\widetilde{\delta}_\Lambda^\circ$ is a toral arrangement complement in a torus, so $\Gr_{2k-2}^WH^{2k-2}(\widetilde{\delta}_\Lambda^\circ)=\Gr_{2k}^WH^{2k-1}(\widetilde{\delta}_\Lambda^\circ)=0$ for $k\ge 2$. Thus $\Gr_F^k\Gr_{2k}^WH^{2k-1}(D_\Lambda^o)=0$ for $k\ge 3$.
\end{proof}
\section{Putting together: spectral sequence for a filtered topological space}
In this section, we will use the spectral sequence for a filtered topological space and prove \Cref{thm:main_thm}. Indeed, denote by $D^{[p]}$ (the closure of) the union of all the boundary strata of dimension at most $p$. As a convention, we put $D^{[-1]}=\emptyset$ and $D^{[n-1]}=\overline\cH$ (note that for $\mu=(m_1,\ldots,m_n)$, we have $\text{dim}\,(\overline\cH)=n-1$). Then we have a filtration:
\[\overline\cH=D^{[n-1]}\supset D^{[n-2]}\supset\ldots\supset D^{[-1]}=\emptyset.\]
Associated to this filtration is the spectral sequence:
\[E_1^{p,q}=H_c^{p+q}(D^{[p]}\setminus D^{[p-1]}) \implies H^{p+q}(\overline\cH),\]
whose differentials are compatible with the natural mixed Hodge structures (see \cite[Lemma 3.8]{arapura_leray_motivic}). Here $D^{[p]}\setminus D^{[p-1]}$ is a (disjoint) union of (open) boundary strata of dimension exactly $p$. Each boundary stratum is given by a component of $D_\Lambda^o$ for some enhanced level graph $\Lambda$. Up to finite correspondence, each $D_\Lambda^o$ is a torus-fiber bundle over a product of subvarieties of $M_{0,k}$'s and $M_{1,\ell}$'s. Since $M_{0,k}$ and $M_{1,\ell}$ are affine, it follows that $D_\Lambda^o$ is also affine. Consequently, the spectral sequence is a first quadrant spectral sequence (i.e., $E_1^{p,q}=0$ for $p<0$ or $q<0$). Additionally, it is also clear that $E_1^{p,q}$ is trivial above the diagonal $p=q$ (i.e., $E_1^{p,q}=0$ for $q>p$), simply due to dimension consideration.

Since the Hodge structure on $H^{p+q}_c(\overline\cH)=H^{p+q}(\overline\cH)$ is pure of weight $p+q$, only $\Gr_{p+q}^W E_1^{p,q}$ can survive to the $E_\infty$ page. Consequently, to understand the limit of the spectral sequence, we only have to study $\Gr_i^WH^i_c(D_\Gamma^o)$. By Poincar\'e Duality, we have
\[\Gr_i^WH^i_c(D_\Gamma^o)\cong\Gr_{2p-i}^WH^{2p-i}(D_\Gamma^o).\]
So to proceed with the argument \'a l\'a \cite[\S 1]{petersen_genus_one}, we would need that $\Gr_F^k\Gr_{2k}^W H^{2k}(D_\Lambda^o)=0$ unless $k=0$ (which we have already proven \Cref{prop:vanishing_pureweight_general_mu} and \Cref{prop:tautological_cohomology_general_boundary}).

Indeed, when $p+q=2k$ is even then $\Gr_F^k\Gr_{2k}^WH^{p+q}_c(D^{[p]}\setminus D^{[p-1]})$ can be non-trivial only for $p=q$ (otherwise $2k=p+q<2p$). So, only the classes in $E_1^{p,p}$ will contribute to the ring of Hodge cycles $\bigoplus_kH^{k,k}(\overline\cH)$. In fact, the spectral sequence furnishes the injection:
\[H^{p,p}(\overline\cH)=H^{p,p}_c(\overline\cH)\hookrightarrow E_1^{p,p}=H^{2p}_c(D^{[p]}\setminus D^{[p-1]}),\]
which dually gives the surjection via Gysin pushforward:
\[H^0(D^{[p]}\setminus D^{[p-1]})\rightarrow H^{n-1-p,n-1-p}(\overline\cH).\]
That is, $H^{p,p}(\overline\cH)$ consists only of classes generated by the fundamental classes of the codimension $p$ boundary strata. This completes the proof of \Cref{thm:main_thm}.
\subsection*{Relations between boundary strata}
Now, we will look into the relations among the codimension $p$ boundary strata in the tautological cohomology $RH^{2p}(\overline\cH(\mu))$. As discussed in \cite{petersen_genus_one}, these still will be given by analyzing the differentials that start at $E_r^{p,p}$ for each page $r$. Since $E_r^{p,p}$ underlies pure Hodge structures and the classes all have Hodge type $(p,p)$, these differentials then land on $\Gr_F^p\Gr_{2p}^WE_r^{p+r,p-r+1}$, which is obtained by a surjective quotient of $\Gr_F^p\Gr_{2p}^WH^{2p+1}_c(D^{[p+r]}\setminus D^{[p+r-1]})$. By Poincar\'e duality, this latter space is isomorphic to $\Gr_F^r\Gr_{2r}^WH^{2r-1}(D^{[p+r]}\setminus D^{[p+r-1]})$.

Now, let us assume $\mu=(\mu_0,0^{n-4})$ with $\mu_0=(m_1,m_2,m_3,m_4)$ and $\mid m_i\mid\le \text{gcd}(m_1,m_2,m_3,m_4)$ for some $i$ (of course the strict inequality implies only three $m_j$'s are non-trivial). Then, for any enhanced level graph, the genus one component again represents a stratum of differentials whose signature is either of the form $(\mu_0,0^k)$ or has at most three non-trivial entries. Thus, by \Cref{cor:odd_cohomology_mi_isgcd}, \Cref{prop:odd_cohomology_three_nonzero} and \Cref{cor:graded_odd_cohomology_boundary_strata}, for any stratum (including the codimension 0 one, i.e. $\cH(\mu)$ itself), the graded piece of the cohomology $\Gr_F^{r}\Gr_{2r}^WH^{2r-1}$ is trivial unless $r=1,2$ and for $r=2$, these are exactly ``Getzler-type'' relations coming from the classes in $\Gr_4^WH^3(F(U,k))^{SL_2(\bZ)}$ for some $k$. This completes the proof of \Cref{prop:relations_special_case}.
\appendix
\section{Birational types in genus one}\label[appendix]{sec:birational_strata}
In this appendix, we prove that the birational type of the stratum $\cH(m_1,\ldots,m_n)$ of differentials in genus one (i.e., $\sum_im_i=0$) is determined by $d\coloneqq \text{gcd}(m_1,\ldots,m_n)$, that is, $\cH(m_1,\ldots,m_n)$ is birational to $\cH(d,0^{n-2},-d)$. For $d=1$, we use the convention that $\cH(d,0^{n-2},-d)$ is simply the open boundary divisor $\delta_{0;\{1,n\}}^o\subset \overline\cM_{1,n}$, which is isomorphic to an open subset of $\cM_{1,n-1}$. This will allow us to reduce large part of our discussion in adapting Petersen's argument to the case of simpler stratum $\cH(d,0^{n-2},-d)$.

First, we start with the following observation from linear algebra.
\begin{prop}\label{prop:SLnZ}
Let $n\ge 3$ and let $m=(m_1,\dots,m_n)\in\bZ^n$ satisfy
\[
\gcd(m_1,\dots,m_n)=1
\qquad\text{and}\qquad
m_1+\cdots+m_n=0.
\]
Then there exists a matrix $M\in \SL_n(\bZ)$ whose first row is $m$, and such that the sums of the entries of each of the rows $2,3,\dots,n$ is equal to~$1$.
\end{prop}

\begin{proof}
Denote
\[
H\coloneqq\{(v_1,\dots,v_n)\in\bZ^n:\ v_1+\cdots+v_n=0\}\subset\bZ^n\,.
\]
This is a rank $n-1$ integral lattice, and by assumption $m\in H$. Moreover, since $m\in\bZ^n$ is primitive by assumption, it can be completed to a generating set $m,\alpha_1,\dots,\alpha_{n-2}\in H$ of the integral lattice~$H$. Since the unit coordinate vector in any direction, for example the coordinate vector~$e_1\coloneqq (1,0,\dots,0)\in\bZ^n$, together with~$H$ generates $\bZ^n$. Thus $m,\alpha_1,\dots,\alpha_{n-2},e_1$ form a $\bZ$-basis of $\bZ^n$. In particular if we form these altogether~$n$ vectors into an integral $n\times n$ matrix $M$, then $M$ is invertible, and thus up to permuting some of the vectors (or replacing $\alpha_1$ by $-\alpha_1$), $M\in\SL_n(\bZ)$.

But now let us add the row $e_1$ to each of the $\alpha_1,\dots,\alpha_{n-2}$, and denote the resulting rows $\beta_i$. This is an elementary transformation, and thus does not change the determinant of~$M$, so the resulting matrix remains in $\SL_n(\bZ)$, while since each $\alpha_i\in H$, the sum of the entries of each $\beta_i$ is equal to $1$. Thus the matrix $M$ with rows $m,\beta_1,\dots,\beta_{n-2},e_1$ satisfies the conditions of the proposition.
\end{proof}
As a corollary, we have the following:
\begin{cor}\label{cor:birational_strata}
  Let $\mu=(m_1,\ldots,m_n)$ with $\text{gcd}(m_1,\ldots,m_n)=d$ and $\sum_im_i=0$. Then the strata of meromorphic 1-differentials $\cH(\mu)$ and $\cH(d,0^{n-2},-d)$ are birational.
\end{cor}
If $d=1$, we interpret $\cH(d,0^{n-2},-d)$ as the interior of the boundary divisor $\delta_{0;\{1,n\}}\subset\overline{\cM}_{1,n}$, which then is isomorphic to $\cM_{1,n-1}$.
\begin{proof}
  Let $M$ be the matrix given by the preceding proposition for $m=\mu/d$. As in the proof, we assume the first row is given by $m$ and the last row by $e_1$. Now denote by $N$ the new matrix we obtain from $M$ by further adding $e_1$ (i.e. the last row) to $m$ (i.e. the first row). So $N$ still lies in $SL_2(\mathbb{Z})$. If $E$ is a smooth elliptic curve and $\text{\textbf{p}}= (p_1,\ldots,p_n)$ is an $n$-tuple of points on $E$ then $N\text{\textbf{p}}$ is an $n$-tuple of divisors of degree 1 on $E$. Since any degree 1 divisor on $E$ has unique representative via an effective divisor (by Riemann-Roch), we can rewrite $N\text{\textbf{p}}$ as he $n$-tuple $(q_1,\ldots,q_n)$ of points on $E$. In particular, we have $q_1\sim p_1+\sum_i(m_i/d)p_i$ and $q_n=p_1$, so if $(E;p_1,\ldots,p_n)\in \cH(\mu)$ then $dq_1\sim dq_n$. That is, $N$ defines a birational map $\cH(\mu)\dashrightarrow \cH(d,0^{n-2},-d)$ -- since $N\in SL_n(\mathbb{Z})$, this rational map is invertible. This completes the proof.
\end{proof}
\bibliography{refs}
\bibliographystyle{plain}
\end{document}